\documentclass[12pt]{amsart}       
\usepackage{ifpdf}
\usepackage{txfonts}
\usepackage{amssymb}
\usepackage{eucal}
\usepackage{graphicx}
\usepackage{amsmath}
\usepackage{mathrsfs}
\usepackage{amscd}
\usepackage[all]{xy}           
\usepackage{amsfonts,latexsym}
\usepackage{xspace}
\usepackage{epsfig}
\usepackage{float}
\usepackage{color}
\usepackage{fancybox}
\usepackage{colordvi}
\usepackage{multicol}
\usepackage{colordvi}
\usepackage{tikz}
\usepackage{tikz-cd}
\usetikzlibrary{trees,positioning,calc}
\usepackage{wasysym}
\ifpdf
  \usepackage[colorlinks,final,backref=page,hyperindex]{hyperref}
\else
  \usepackage[colorlinks,final,backref=page,hyperindex,hypertex]{hyperref}
\fi
\usepackage{enumerate}

\newcommand{\nc}{\newcommand}
\newcommand{\delete}[1]{}	
\nc{\mlabel}[1]{\label{#1}}  
\nc{\mcite}[2][]{\if\relax\detokenize{#1}\relax\cite{#2}\else\cite[#1]{#2}\fi}  
\nc{\mref}[1]{\ref{#1}}  
\nc{\meqref}[1]{\eqref{#1}} %
\nc{\mbibitem}[1]{\bibitem{#1}} 

\delete{
\nc{\mlabel}[1]{\label{#1}  
{\hfill \hspace{1cm}{\small\tt{{\ }\hfill(#1)}}}}
\nc{\mcite}[2][]{\if\relax\detokenize{#1}\relax\cite{#2}\else\cite[#1]{#2}\fi{\small{\tt{{\ }(#2)}}}}  
\nc{\mref}[1]{\ref{#1}{{\tt{{\ }(#1)}}}}  
\nc{\meqref}[1]{\eqref{#1}{{\tt{{\ }(#1)}}}}  
\nc{\mbibitem}[1]{\mbibitem{#1}} 
}
\DeclareRobustCommand{\maplink}[2]{\hyperref[#1]{#2\ \text{(\ref*{#1})}}}

\newtheorem{theorem}{Theorem}[section]

\newtheorem{coro}[theorem]{Corollary}

\newtheorem{prop}[theorem]{Proposition}

\theoremstyle{definition}
\newtheorem{defn}[theorem]{Definition}
\newtheorem{remark}[theorem]{Remark}

\makeatletter
\renewcommand\paragraph{\@startsection{paragraph}{4}{\z@}%
  {1.25ex \@plus 1ex \@minus .2ex}{-1em}%
  {\normalfont\normalsize\itshape}}
\makeatother

\nc{\tred}[1]{\textcolor{red}{#1}}
\nc{\tblue}[1]{\textcolor{blue}{#1}}
\nc{\tgreen}[1]{\textcolor{green}{#1}}
\nc{\tpurple}[1]{\textcolor{purple}{#1}}
\nc{\btred}[1]{\textcolor{red}{\bf #1}}
\nc{\btblue}[1]{\textcolor{blue}{\bf #1}}
\nc{\btgreen}[1]{\textcolor{green}{\bf #1}}
\nc{\btpurple}[1]{\textcolor{purple}{\bf #1}}
\nc{\NN}{{\mathbb N}}
\nc{\ncsha}{{\mbox{\cyr X}^{\mathrm NC}}} \nc{\ncshao}{{\mbox{\cyr
X}^{\mathrm NC}_0}}

\newcommand{\efootnote}[1]{}

\nc{\sha}{{\mbox{\cyr X}}}  
\nc{\ssha}{{\mbox{\cyrs X}}} 
\nc{\shpr}{\diamond}    
\nc{\shp}{\ast} \nc{\shplus}{\shpr^+}
\nc{\shprc}{\shpr_c}  
\nc{\msh}{\ast} \nc{\zprod}{m_0} \nc{\oprod}{m_1}
\nc{\vep}{\varepsilon} \nc{\labs}{\mid\!} \nc{\rabs}{\!\mid}
\nc{\sqmon}[1]{\langle #1\rangle}

\nc{\mmbox}[1]{\mbox{\ #1\ }} \nc{\dep}{\mrm{dep}} \nc{\fp}{\mrm{FP}}
\nc{\rchar}{\mrm{char}} \nc{\End}{\mrm{End}} \nc{\Fil}{\mrm{Fil}}
\nc{\Mor}{Mor\xspace} \nc{\gmzvs}{gMZV\xspace}
\nc{\gmzv}{gMZV\xspace} \nc{\mzv}{MZV\xspace}
\nc{\mzvs}{MZVs\xspace} \nc{\Hom}{\mrm{Hom}} \nc{\id}{\mrm{id}}
\nc{\im}{\mrm{im}} \nc{\incl}{\mrm{incl}} \nc{\map}{\mrm{Map}}
\nc{\mchar}{\rm char} \nc{\nz}{\rm NZ} \nc{\supp}{\mathrm Supp}
\nc{\img}{\operatorname{Im}}

\nc{\Alg}{\mathbf{Alg}} \nc{\Bax}{\mathbf{Bax}} \nc{\bff}{\mathbf f}
\nc{\bfk}{{\bf k}} \nc{\bfone}{{\bf 1}} \nc{\bfx}{\mathbf x}
\nc{\bfy}{\mathbf y}
\nc{\base}[1]{\bfone^{\otimes ({#1}+1)}} 
\nc{\Cat}{\mathbf{Cat}}

\nc{\detail}{\marginpar{\bf More detail}
    \noindent{\bf Need more detail!}
    \svp}
\nc{\Int}{\mathbf{Int}} \nc{\Mon}{\mathbf{Mon}}
\nc{\rbtm}{{shuffle }} \nc{\rbto}{{Rota-Baxter }}
\nc{\remarks}{\noindent{\bf Remarks: }} \nc{\Rings}{\mathbf{Rings}}
\nc{\Sets}{\mathbf{Sets}} \nc{\wtot}{\widetilde{\odot}}
\nc{\wast}{\widetilde{\ast}} \nc{\bodot}{\bar{\odot}}
\nc{\bast}{\bar{\ast}} \nc{\hodot}[1]{\odot^{#1}}
\nc{\hast}[1]{\ast^{#1}} \nc{\mal}{\mathcal{O}}
\nc{\tet}{\tilde{\ast}} \nc{\teot}{\tilde{\odot}}
\nc{\oex}{\overline{x}} \nc{\oey}{\overline{y}}
\nc{\oez}{\overline{z}} \nc{\oef}{\overline{f}}
\nc{\oea}{\overline{a}} \nc{\oeb}{\overline{b}}
\nc{\weast}[1]{\widetilde{\ast}^{#1}}
\nc{\weodot}[1]{\widetilde{\odot}^{#1}} \nc{\hstar}[1]{\star^{#1}}
\nc{\lae}{\langle} \nc{\rae}{\rangle}
\nc{\lf}{\lfloor}
\nc{\rf}{\rfloor}

\nc{\dfgen}{V} \nc{\dfrel}{R}
\nc{\dfgenb}{\vec{v}} \nc{\dfrelb}{\vec{r}}
\nc{\dfgene}{v} \nc{\dfrele}{r}

\nc{\dftimes}{\blacksquare}

\nc{\oeq}[1]{\stackrel{(#1)}{=}}

\nc{\QQ}{{\mathbb Q}}
\nc{\RR}{{\mathbb R}} \nc{\ZZ}{{\mathbb Z}}

\nc{\cala}{{\mathcal A}} \nc{\calb}{{\mathcal B}}
\nc{\calc}{{\mathcal C}}
\nc{\cald}{{\mathcal D}} \nc{\cale}{{\mathcal E}}
\nc{\calf}{{\mathcal F}} \nc{\calg}{{\mathcal G}}
\nc{\calh}{{\mathcal H}} \nc{\cali}{{\mathcal I}}
\nc{\call}{{\mathcal L}} \nc{\calm}{{\mathcal M}}
\nc{\caln}{{\mathcal N}} \nc{\calo}{{\mathcal O}}
\nc{\calp}{{\mathcal P}} \nc{\calr}{{\mathcal R}}
\nc{\cals}{{\mathcal S}} \nc{\calt}{{\mathcal T}}
\nc{\calu}{{\mathcal U}} \nc{\calw}{{\mathcal W}} \nc{\calk}{{\mathcal K}}
\nc{\calx}{{\mathcal X}} \nc{\CA}{\mathcal{A}}   \nc{\calq}{\mathcal{Q}}

\nc{\fraka}{{\mathfrak a}} \nc{\frakA}{{\mathfrak A}}
\nc{\frakb}{{\mathfrak b}} \nc{\frakB}{{\mathfrak B}}
\nc{\frakD}{{\mathfrak D}} \nc{\frakF}{\mathfrak{F}}
\nc{\frakf}{{\mathfrak f}} \nc{\frakg}{{\mathfrak g}}
\nc{\frakH}{{\mathfrak H}} \nc{\frakL}{{\mathfrak L}}
\nc{\frakM}{{\mathfrak M}} \nc{\bfrakM}{\overline{\frakM}}
\nc{\frakm}{{\mathfrak m}} \nc{\frakP}{{\mathfrak P}}
\nc{\frakN}{{\mathfrak N}} \nc{\frakp}{{\mathfrak p}}
\nc{\frakS}{{\mathfrak S}} \nc{\frakT}{\mathfrak{T}}

\font\cyr=wncyr10 \font\cyrs=wncyr7

\nc{\vsa}{\vspace{-.1cm}} \nc{\vsb}{\vspace{-.2cm}}
\nc{\vsc}{\vspace{-.3cm}} \nc{\vsd}{\vspace{-.4cm}}
\nc{\vse}{\vspace{-.5cm}}

\nc{\lir}[1]{\textcolor{red}{#1}}  

\nc{\shap}{\,{\mbox{\cyrs X}}\,}
\begin{document}

\title[Localization of Zinbiel algebras]{Localization of Zinbiel algebras}

\author{Li Guo}
\address{Department of Mathematics and Computer Science, Rutgers University, Newark, NJ 07102, USA}
\email{liguo@rutgers.edu}

\author{Shukun Wang}
\address{School of Mathematics and Big Data, Anhui University of Science and Technology, Huainan 232001, China}
\email{shukun\_wang@aust.edu.cn}

\author{Yi Zhang}
\address{School of Mathematics and Statistics; Center for Applied Mathematics of Jiangsu Province/Jiangsu International Joint Laboratory on System Modeling and Data Analysis, Nanjing University of Information Science and Technology, Nanjing, Jiangsu 210044, P. R. China}
\email{zhangy2016@nuist.edu.cn}

\begin{abstract}
The Zinbiel and Leibniz operads are Koszul dual. Zinbiel algebras split commutative associativity and arise from commutative Rota-Baxter algebras of weight zero. Localization is classical for commutative algebras and has been developed for commutative Rota-Baxter algebras. We study the localization of Zinbiel algebras and its relations with these two localizations.

We construct the localization of augmented Zinbiel algebras with respect to the sub-adjacent commutative product, and give quotient and pushout descriptions via universal enveloping Zinbiel algebras. The homomorphism from the ordinary localization to the sub-adjacent algebra of the Zinbiel localization is injective for free Zinbiel algebras. In general it might not be the case even when the associative multiplication and the right Zinbiel action by each denominator are injective. 

We also construct a comparison homomorphism from the localization of the universal Rota-Baxter envelope to the Rota-Baxter envelope of the Zinbiel localization. We obtain its surjectivity and determine its kernel. For the free Zinbiel algebra localized at a one-unit, the first comparison homomorphism is injective but not surjective, whereas the second one is surjective but not injective.
\end{abstract}

\subjclass[2020]{17A30, 13B30, 17A50, 17B38}

\keywords{Zinbiel algebra; localization; shuffle algebra; Rota-Baxter algebra; divided powers}
\maketitle

\vspace{-.5cm}

\tableofcontents

\vspace{-.5cm}

\setcounter{section}{0}
\allowdisplaybreaks

\section{Introduction}\mlabel{intro}

We construct the localization of an augmented Zinbiel algebra and study its relations with the ordinary localization and with the localization of its universal enveloping commutative Rota-Baxter
algebra.

\subsection{Localization and Zinbiel algebras}\mlabel{background}

The localization of commutative rings is fundamental in algebraic geometry. Extensions of ordinary localization, such as Ore and universal localizations, have applications in ring theory, representation theory and noncommutative geometry \mcite{Cohn85,HMSTV20,Schofield85,Sten75}. On the categorical level, Gabriel's localization of abelian categories \mcite{Gab62} is closely related to torsion theory \mcite{Sten75}. Gabriel and Zisman \mcite{GZ67} developed the calculus of fractions for categories with applications to homotopy theory. Derived categories provide another important example of categorical localization \mcite{Verdier96}. The preservation of algebra structures over operads under homotopical localization has also been studied \mcite{CGMV10,WhiteYau18}.

In differential algebraic geometry, the quotient rule gives a unique extension of a derivation to the usual localization, in particular to the local rings on differential spectra \mcite{Keigher83,Kolchin73}. The extension is much more complicated for Rota-Baxter algebras, which algebraize integral operators \mcite{Bax60,Gub,Rota69}, since there is no corresponding quotient rule for integration. A construction of localization for commutative Rota-Baxter algebras was carried out in \mcite{CG14} with a view toward extending algebraic geometry to these algebras.

The Zinbiel algebra is naturally situated between the commutative algebra and the commutative Rota-Baxter algebra. A {\bf Zinbiel algebra} $(Z,\circ)$ is a vector space with a bilinear product satisfying
\[
   (a\circ b)\circ c=a\circ(b\circ c)+a\circ(c\circ b),\quad a,b,c\in Z.
\]
Zinbiel algebras were introduced by Loday as dual Leibniz algebras \mcite{Lod95}; they can also be viewed as commutative dendriform algebras \mcite[Section~7]{Lod01}. The Zinbiel and Leibniz operads are Koszul dual. The product $a*b:=a\circ b+b\circ a$ defines the {\bf sub-adjacent commutative algebra} $Z_*$. On the other hand, for a commutative weight-zero Rota-Baxter algebra $(R,P)$, the {\bf Rota-Baxter identity}
\[
   P(a)P(b)=P(aP(b)+bP(a))
\]
implies that $a\circ_P b:=aP(b)$ defines a Zinbiel product on $R$. Its symmetrization $a*_P b:=aP(b)+bP(a)$ is the {\bf double product} of $(R,P)$, in general different from the original multiplication. Thus we have functors
\begin{equation}\mlabel{introrelations}
\begin{tikzcd}[column sep=4em]
 \mathbf{CRB}_0\arrow[r,"\operatorname{Ind}"] &
 \mathbf{Zin}\arrow[r,"\Sigma"] & \mathbf{CAlg}.
\end{tikzcd}
\end{equation}
Here $\mathbf{CRB}_0$, $\mathbf{Zin}$ and $\mathbf{CAlg}$ are the categories of commutative Rota-Baxter algebras of weight zero, Zinbiel algebras and commutative associative algebras, respectively, without unit conditions. The functors are given by $\operatorname{Ind}(R,P):=(R,\circ_P)$ and $\Sigma(Z):=Z_*$.

For example, take $R:=\bfk[t]$ with the integral operator $P(f)(t):=\int_0^t f(u)\,du$. The induced Zinbiel product and its symmetrization are
\[
 f\circ_P g=f\int_0^t g(u)\,du,\quad
 f*_P g=f\int_0^t g(u)\,du+g\int_0^t f(u)\,du.
\]

The half-shuffle construction goes back to Sch\"utzenberger \mcite{Schutz58}. The reduced tensor space $T^+(V)=\oplus_{n\geq 1} V^{\otimes n}$ on a vector space $V$, with its half-shuffle product, is the free Zinbiel algebra on $V$, and its sub-adjacent algebra is the reduced shuffle algebra \mcite{Lod95,Lod04,LV12}. The shuffle recursion arises from integration by parts for iterated integrals \mcite{Chen57,Ree58}, including those used to represent multiple zeta values \mcite{Chapoton22,IKZ} and iterated integrals along paths \mcite{Salvi23}. On the Rota-Baxter side, the free unital commutative Rota-Baxter algebra of weight zero on a unital commutative algebra $A$ is the tensor product of $A$ with the unital shuffle algebra on $A$. Its induced Zinbiel algebra is precisely the free Zinbiel algebra on the vector space $A$ \mcite{GGZ21,Gub,GK}.

\subsection{Localization of Zinbiel algebras}\mlabel{introresults}
To compare the localizations of the algebras in Diagram~\meqref{introrelations}, we use the following version with units and augmentations, together with the enveloping functors:
\begin{equation}\mlabel{introrelationsunital}
\begin{tikzcd}[column sep=4em]
 \mathbf{uCRB}_0\arrow[r,shift left=1ex,"\operatorname{Ind}^+"] &
 \mathbf{AugZin}\arrow[l,shift left=1ex,"U_{\mathrm{RB}}"]\arrow[r,shift left=1ex,"\Sigma"] &
 \mathbf{AugCAlg}\arrow[l,shift left=1ex,"U_{\mathrm{Zin}}"].
\end{tikzcd}
\end{equation}
Here 
\begin{enumerate}
\item $\mathbf{uCRB}_0$ is the category of unital commutative weight-zero Rota-Baxter algebras with unit-preserving Rota-Baxter algebra homomorphisms;
\item $\mathbf{AugZin}$ is the category of augmented Zinbiel algebras $\widetilde Z=\bfk1\oplus Z$ with homomorphisms preserving the unit, augmentation and Zinbiel product on the augmentation ideal (Definition~\mref{augmentedzinbiel}); and  
\item $\mathbf{AugCAlg}$ is the category of augmented unital commutative algebras with augmentation-preserving unital homomorphisms. 
\end{enumerate}
The functor $\operatorname{Ind}^+$ assigns to $(R,P)$ the unitalization of $(R,\circ_P)$, with a new unit distinct from $1_R$. Its left adjoint $U_{\mathrm{RB}}$ assigns to $\widetilde Z$ the universal unital commutative Rota-Baxter envelope of $Z$ (Proposition~\mref{rbenvelope}). The functor $\Sigma(\widetilde Z):=\widetilde Z_*$ has left adjoint $U_{\mathrm{Zin}}$ (Proposition~\mref{uzb}).

Let $S$ be a multiplicative subset of $\widetilde Z_*$ with augmentation $\varepsilon_{\widetilde Z}(S)$ in $\bfk^\times$. The \textbf{Zinbiel localization} of $\widetilde Z$ at $S$ is defined to be an augmented Zinbiel algebra $S^{-1}_{\circ}\widetilde Z$ together with a homomorphism $i_S:\widetilde Z\to S^{-1}_{\circ}\widetilde Z$ that is universal among augmented Zinbiel algebra homomorphisms sending $S$ to units of the sub-adjacent algebra. Section~\mref{zinbiel} establishes its existence and uniqueness and the localization adjunction. In positive characteristic, every member of $S$ is already a unit of $\widetilde Z_*$, so the Zinbiel and ordinary localization homomorphisms are isomorphisms (Proposition~\mref{loglimitation}).

The right part of Diagram~\meqref{introrelationsunital} leads to the comparison with the ordinary localization. The ordinary localization homomorphism $\ell_S:\widetilde Z_*\to S^{-1}\widetilde Z_*$ and the induced homomorphism $(i_S)_*$ are related by the \textbf{commutative comparison homomorphism}  $\alpha_{\widetilde Z,S}$:  
\begin{equation}\mlabel{introlocalization}
\begin{tikzcd}[column sep=6em,row sep=3em]
 \widetilde Z_*\arrow[rr,"(i_S)_*"]\arrow[dr,"\ell_S"'] & & (S^{-1}_{\circ}\widetilde Z)_*\\
 & S^{-1}\widetilde Z_*\arrow[ur,"\alpha_{\widetilde Z,S}\ \text{(Prop. \mref{compat})}"'] &
\end{tikzcd}
\end{equation}

In Section~\mref{construction}, we describe the Zinbiel localization as a quotient of the universal enveloping Zinbiel algebra of the ordinary localization and as a pushout (Theorem~\mref{envelopequotient} and Proposition~\mref{pushoutlocalization}). The homomorphism $\alpha_{\widetilde Z,S}$ is injective for free Zinbiel algebras and, more generally, for Zinbiel algebras admitting a separated multiplicative filtration (Proposition~\mref{freeinjective}), but may have a nonzero kernel even when both ordinary multiplication and the right Zinbiel action by every denominator are injective (Proposition~\mref{regularkernel}). In the free one-generator case, the localization at $1+x$, with $x$ identified with $t$, gives the strict inclusion (Theorem~\mref{logstrict})
\[
 \bfk[t,(1+t)^{-1}]\lhook\joinrel\longrightarrow\bfk[t,(1+t)^{-1},\log(1+t)].
\]

The left part of Diagram~\meqref{introrelationsunital} leads to the comparison with the Rota-Baxter localization. Denote the augmentation ideal of the Zinbiel localization by $L$, so $S^{-1}_{\circ}\widetilde Z=\bfk1\oplus L$. For the universal unital Rota-Baxter envelope $U_{\mathrm{RB}}(Z)$, with structure homomorphism $\iota_Z$ and operator $P_Z$, let $S_P$ be the image of $S$ under the unital algebra homomorphism
\[
 \sigma_Z:\widetilde Z_*\longrightarrow U_{\mathrm{RB}}(Z),\quad c1+z\longmapsto c1+P_Z(\iota_Z(z)).
\]
Let $j$ be the Rota-Baxter localization homomorphism at $S_P$ \mcite{CG14}. In Section~\mref{rbsection}, we obtain the following commutative diagram of Rota-Baxter algebras:
\begin{equation}\mlabel{introrblocalization}
\begin{tikzcd}[column sep=6em,row sep=3em]
 & \operatorname{Loc}_{\mathrm{RB}}(U_{\mathrm{RB}}(Z),S_P)\arrow[dr,"\gamma_{\widetilde Z,S}\ \text{(Prop. \mref{rbfactorization})}"] &\\
 U_{\mathrm{RB}}(Z)\arrow[ur,"j"]\arrow[rr,"U_{\mathrm{RB}}(i_S|_Z)"'] & & U_{\mathrm{RB}}(L).
\end{tikzcd}
\end{equation}
We call $\gamma_{\widetilde Z,S}$ the \textbf{Rota-Baxter comparison homomorphism}. It is surjective, and its kernel is determined in Theorem~\mref{comparison}. The two comparison triangles are related by the commutative diagram \meqref{comparisons} in Proposition~\mref{rbfactorization}. For a free Zinbiel algebra on $V$ localized at $1+v$, with $0\ne v\in V$, the commutative comparison is injective but not surjective, whereas the Rota-Baxter comparison is surjective but not injective (Corollary~\mref{rb-free-comparison}).

\noindent
{\bf Notation.} Throughout the paper, $\bfk$ is a field of characteristic zero except in Proposition~\mref{loglimitation}. All algebras, modules, tensor products and homomorphisms are over $\bfk$. We write the composition of homomorphisms by juxtaposition, reserving $\circ$ for the Zinbiel product and its extended right action.

\section{Localization of augmented Zinbiel algebras}\mlabel{zinbiel}

We first give the augmented and free Zinbiel algebras used in the construction. We then establish the existence and uniqueness of a Zinbiel localization by adjoining inverses for the sub-adjacent commutative product, and prove the localization adjunction.

\subsection{Augmented and free Zinbiel algebras}\mlabel{preliminaries}

Recall that a {\bf Zinbiel algebra}~\mcite{Lod95} $(Z,\circ_Z)$ is a vector space equipped with a bilinear product $\circ_Z:Z\otimes Z\to Z$ satisfying the identity
\begin{equation}\mlabel{zinidentity}
(a\circ_Z b)\circ_Z c=a\circ_Z(b\circ_Z c)+a\circ_Z(c\circ_Z b), \quad a,b,c\in Z.
\end{equation}
The {\bf symmetrized product}
\begin{equation}\mlabel{zadjacent}
   a*_Z b:=a\circ_Z b+b\circ_Z a,\quad a,b\in Z,
\end{equation}
is commutative. It is also associative since, by Eq.~\meqref{zinidentity},
\[
(a*_Z b)*_Z c=a\circ_Z(b*_Z c)+b\circ_Z(a*_Z c)+c\circ_Z(a*_Z b),
\]
which is symmetric in $a,b,c$. We call $(Z,*_Z)$ the {\bf sub-adjacent commutative algebra} of $Z$ and denote it by $Z_*$.

\begin{defn}\mlabel{augmentedzinbiel}
An {\bf augmented Zinbiel algebra} is a vector space $\widetilde Z$ equipped with a distinguished element $1$ and a linear homomorphism $\varepsilon_{\widetilde Z}:\widetilde Z\to\bfk$ satisfying $\varepsilon_{\widetilde Z}(1)=1$, together with a Zinbiel product $\circ_Z$ on $Z:=\ker\varepsilon_{\widetilde Z}$. We call $\varepsilon_{\widetilde Z}$ the {\bf augmentation} and $Z$ the {\bf augmentation ideal}.
\end{defn}

A {\bf homomorphism of augmented Zinbiel algebras} is a linear homomorphism preserving the distinguished elements and augmentations, whose restriction to the augmentation ideals is a Zinbiel algebra homomorphism. Let $\mathbf{AugZin}$ denote the category of augmented Zinbiel algebras. A {\bf Zinbiel ideal} of $\widetilde Z$ is a subspace $J\subseteq Z$ stable under the left and right multiplication by elements of $Z$. Then the quotient $Z/J$ is a Zinbiel algebra, and the quotient $\widetilde Z/J$ is an augmented Zinbiel algebra.

Given a Zinbiel algebra $(Z,\circ_Z)$, its {\bf unitalization} is the augmented Zinbiel algebra $\widetilde Z:=\bfk1\oplus Z$ with the given product on $Z$, the distinguished element $1$ and the augmentation $\varepsilon_{\widetilde Z}(c1+z):=c$. Conversely, given an augmented Zinbiel algebra $\widetilde{Z}$, the condition $\varepsilon_{\widetilde Z}(1)=1$ implies that $\widetilde Z=\bfk1\oplus Z$. These two processes give mutually inverse equivalences  between the categories $\mathbf{AugZin}$ and $\mathbf{Zin}$.

The product $*_Z$ extends to a unital commutative product $*$ on $\widetilde Z$ by the usual unitalization:
\begin{equation}\mlabel{unitizedproduct}
(c1+x)*(d1+y):=cd1+cy+dx+x*_Z y,\quad c,d\in\bfk,\quad x,y\in Z.
\end{equation}
Since $\varepsilon_{\widetilde Z}(a*b)=\varepsilon_{\widetilde Z}(a)\varepsilon_{\widetilde Z}(b)$ for $a,b\in\widetilde Z$, the algebra $\widetilde Z_*:=(\widetilde Z,*)$ is an augmented unital commutative algebra, called the {\bf sub-adjacent commutative algebra} of $\widetilde Z$.

By Eqs.~\meqref{zinidentity} and~\meqref{zadjacent}, the Zinbiel product $\circ_Z$ gives $Z$ the structure of a right module over the nonunital algebra $Z_*$. To extend it to a unital right module over the unitalization $\widetilde Z_*$, the unit must act as the identity. Since $\widetilde Z=\bfk1\oplus Z$, bilinearity then determines the extension uniquely as
\begin{equation}\mlabel{extendedrightaction}
\circ:Z\otimes\widetilde Z\to Z,\quad z\circ(c1+x):=cz+z\circ_Z x,\quad c\in\bfk,\quad x,z\in Z.
\end{equation}
In particular $z\circ1=z$ by Eq.~\meqref{extendedrightaction}. To verify the right module identity, take $a=c1+x$ and $b=d1+y$, with $c,d\in\bfk$ and $x,y\in Z$. Then   it follows from Eqs.~\meqref{zinidentity} and~\meqref{zadjacent} that
\begin{align*}
 (z\circ a)\circ b
 &=cdz+d(z\circ_Z x)+c(z\circ_Z y)+(z\circ_Z x)\circ_Z y\\
 &=cdz+d(z\circ_Z x)+c(z\circ_Z y)+z\circ_Z(x*_Z y)\\
 &=z\circ(a*b),
\end{align*}
where the last equality follows from Eqs.~\meqref{unitizedproduct} and~\meqref{extendedrightaction}. Thus the extension is a unital right $\widetilde Z_*$-module action and satisfies
\begin{equation}\mlabel{zinrightaction1129}
 (z\circ a)\circ b=z\circ(a*b),\quad z\in Z,\quad a,b\in\widetilde Z.
\end{equation} By
Eqs.~\meqref{unitizedproduct} and~\meqref{extendedrightaction}, we obtain that an augmented Zinbiel algebra homomorphism preserves the sub-adjacent commutative product and the extended right action. We use $\circ$ also for its restriction to $Z\otimes Z$ when the algebra is clear from the context.

Equivalently, an augmented Zinbiel algebra can be defined as an augmented unital commutative algebra $(A,*,\varepsilon_A)$ together with a Zinbiel product on $\ker\varepsilon_A$ whose symmetrization is the restriction of $*$. 

For a vector space $V$, let
\[
   F_{\mathrm{Zin}}(V):=T^+(V):=\bigoplus_{n\ge1}V^{\otimes n}.
\]
For pure tensors $u=a_1\otimes\cdots\otimes a_p$ and $v=b_1\otimes\cdots\otimes b_q$, the {\bf left half-shuffle} is
\[
   u\circ_F v
   :=a_1\otimes\bigl((a_2\otimes\cdots\otimes a_p)
       \mathbin{\shap}(b_1\otimes\cdots\otimes b_q)\bigr),
\]
where $\shap$ is the shuffle product and the empty tensor is its unit. This is the {\bf free Zinbiel algebra} on $V$, and its sub-adjacent product is the shuffle product \mcite{Lod95}. For the unitalization 
$$\widetilde F_{\mathrm{Zin}}(V):=\bfk1_F\oplus F_{\mathrm{Zin}}(V),$$ 
the sub-adjacent algebra  $\operatorname{Sh}(V):=\widetilde F_{\mathrm{Zin}}(V)_*$ is the {\bf unital shuffle algebra}.

\begin{prop}\mlabel{ufz}
Let $V$ be a vector space. The unitalization $\widetilde F_{\mathrm{Zin}}(V)$ is the free augmented Zinbiel algebra on $V$. More precisely, for any augmented Zinbiel algebra $\widetilde Y=\bfk1\oplus Y$ and any linear homomorphism $f:V\to Y$, there is a unique augmented Zinbiel algebra homomorphism $\widetilde f:\widetilde F_{\mathrm{Zin}}(V)\to\widetilde Y$ whose restriction to $V$ is $f$. In particular, $\widetilde F_{\mathrm{Zin}}(V)$ is generated by $V$ and the scalar unit.
\end{prop}

\begin{proof}
By the freeness of $F_{\mathrm{Zin}}(V)$, there is a unique Zinbiel algebra homomorphism $g:F_{\mathrm{Zin}}(V)\to Y$ extending $f$.  Define 

$$ 
\widetilde f:\widetilde F_{\mathrm{Zin}}(V)\to \widetilde Y, \quad 
   \widetilde f(\lambda1_F+w):=\lambda1_{\widetilde Y}+g(w)
   ,\quad \lambda\in\bfk,\quad w\in F_{\mathrm{Zin}}(V).
$$
By the construction, $\widetilde f$ preserves the distinguished elements and the augmentations. Its restriction preserves the Zinbiel products because $g$ is a Zinbiel algebra homomorphism. Thus $\widetilde f$ is an augmented Zinbiel algebra homomorphism extending $f$. Furthermore, it preserves the extended right actions, since for $c\in\bfk$ and $w,w'\in F_{\mathrm{Zin}}(V)$,
\[
\widetilde f(w\circ(c1_F+w'))=cg(w)+g(w)\circ g(w')=g(w)\circ\widetilde f(c1_F+w').
\] Any such extension takes the same value on $1_F$ and restricts to $g$ by the freeness. Hence it agrees with $\widetilde f$ on $\widetilde F_{\mathrm{Zin}}(V).$ Finally, as $V$ generates $F_{\mathrm{Zin}}(V)$, it follows that $V$ and $1_F$ generate $\widetilde F_{\mathrm{Zin}}(V)$. 
\end{proof}

\subsection{Definition and existence of localization}\mlabel{locexistence}
We use the unital sub-adjacent product for inversion in our localization, since Eq.~\meqref{extendedrightaction} extends the Zinbiel product only as a right module action.
\begin{defn}\mlabel{localizationdef}
Let $\widetilde Z$ be an augmented Zinbiel algebra.
\begin{enumerate}
\item 
A multiplicative subset $S\subseteq\widetilde Z_*$ 
is called {\bf admissible} if 
$\varepsilon_{\widetilde Z}(S)\subseteq\bfk^\times$.
We call $(\widetilde Z,S)$ with $S$ admissible
a {\bf Zinbiel localization pair}.
\item 
A \textbf{Zinbiel localization of $\widetilde Z$} at an admissible multiplicative subset $S$ is an augmented Zinbiel algebra $S^{-1}_{\circ}\widetilde Z$ together with a homomorphism $i_S:\widetilde Z\to S^{-1}_{\circ}\widetilde Z$ such that \begin{enumerate}
\item for any $s\in S$, $i_S(s)$ is invertible in the sub-adjacent algebra $(S^{-1}_{\circ}\widetilde Z)_*$, \item every homomorphism $f:\widetilde Z\to\widetilde Y$ for which $f(s)$ is invertible in $\widetilde Y_*$ for all $s\in S$ (an {\bf $S$-inverting homomorphism}) factors uniquely through $i_S$.
\end{enumerate}
\end{enumerate}
\end{defn}

Let
\begin{equation}\mlabel{localizationmaps}
 \ell_S:\widetilde Z_*\to S^{-1}\widetilde Z_*,\quad
 (i_S)_*:\widetilde Z_*\to (S^{-1}_{\circ}\widetilde Z)_*
\end{equation}
be the ordinary localization homomorphism and the homomorphism induced by $i_S$, respectively. Every augmented Zinbiel algebra homomorphism preserves the augmentation, and the augmentation of a unit is nonzero. Thus an $S$-inverting homomorphism can exist only if $\varepsilon_{\widetilde Z}(s)\ne0$ for every $s\in S$. 
Under this condition, the augmentation extends to the ordinary localization by $\varepsilon(a/s):=\varepsilon_{\widetilde Z}(a)/\varepsilon_{\widetilde Z}(s)$.

Let $E$ be the vector space with basis $\{u_s\mid s\in S\}$ of formal symbols. Let $(F,\circ_F)$ be the free Zinbiel algebra on $Z\oplus E$ \mcite[Proposition~1.8]{Lod95}, and let $\widetilde F:=\bfk1\oplus F$ be its unitalization. The sub-adjacent product is denoted by $*_F$.

Regard $Z$ as a subspace of the generators of $F$ and $\widetilde Z$ as a vector subspace of $\widetilde F$.  Denote by $J\subseteq F$ the Zinbiel ideal generated by
\begin{equation} \mlabel{e:reln}
  a\circ_F b-a\circ_Z b,\quad a,b\in Z,\quad
  \quad s*_F\bigl(\varepsilon_{\widetilde Z}(s)^{-1}\,1+u_s\bigr)-1,\quad s\in S.
\end{equation}
The second relation has augmentation $\varepsilon_{\widetilde Z}(s)\varepsilon_{\widetilde Z}(s)^{-1}-1=0$. Thus both sets of generators lie in $F$.

Let $p:\widetilde F\to\widetilde F/J$ be the quotient homomorphism, and set $i:=p|_{\widetilde Z}$.

\begin{theorem}\mlabel{lzb}
For a Zinbiel localization pair $(\widetilde Z,S)$, the pair $(\widetilde F/J,i)$ constructed above is a Zinbiel localization of $\widetilde Z$ at $S$. For any two localizations $(\widetilde Y,i)$ and $(\widetilde Y',i')$ of $\widetilde Z$ at $S$, there is a unique isomorphism $h:\widetilde Y\to\widetilde Y'$ satisfying $h i=i'$.
\end{theorem}

\begin{proof}
By the first relation in \meqref{e:reln}, the restriction $i$ is an augmented Zinbiel algebra homomorphism. It follows from the second relation in \meqref{e:reln} that $\varepsilon_{\widetilde Z}(s)^{-1}\,1+p(u_s)$ is the inverse of $i(s)$ with respect to the sub-adjacent product.
Now let $f:\widetilde Z\to\widetilde Y=\bfk1\oplus Y$ be an augmented Zinbiel algebra homomorphism inverting $S$. Let $a\in Z$ and $s\in S$. Since $\varepsilon_{\widetilde Y}(f(s)^{*-1})=\varepsilon_{\widetilde Z}(s)^{-1}$, the assignments
\[
   a\longmapsto f(a),\quad
   u_s\longmapsto f(s)^{*-1}-\varepsilon_{\widetilde Z}(s)^{-1}\,1
\]
take values in $Y$. By the freeness of $F$, these assignments extend to a Zinbiel algebra homomorphism $g:F\to Y$, and its unital extension sends $\lambda1+w$ to $\lambda1+g(w)$. The first set of relations in \meqref{e:reln} is sent to zero because $f$ preserves $\circ_Z$, and it follows from $f(s)*f(s)^{*-1}=1$ that the second set of relations is also sent to $0$. Then we obtain $\overline f:\widetilde F/J\to\widetilde Y$ with $\overline f i=f$. Every such factorization sends $i(a)$ to $f(a)$ for $a\in Z$ and sends $p(u_s)$ to $
f(s)^{*-1}-\varepsilon_{\widetilde Z}(s)^{-1}\,1,$ by the uniqueness of the inverse of $f(s)$. The quotient is generated by $i(Z)$, the $p(u_s)$ and the unit, so $\overline f$ is unique. Hence $(\widetilde F/J,i)$ satisfies Definition~\mref{localizationdef}. If there is another pair $(\widetilde Y',i')$ satisfying
Definition~\mref{localizationdef}, then by the universal property of
$(\widetilde F/J,i)$, there is a unique augmented Zinbiel
homomorphism $u:\widetilde F/J\to \widetilde Y'$ such that $u i=i'$. Similarly, it follows from
the universal property of $(\widetilde Y',i')$ that there is a unique
augmented Zinbiel algebra homomorphism $v:\widetilde Y'\to\widetilde F/J$ such that $v i'=i$. Then we have
\[
\begin{aligned}
   (v u) i  &= v i' = i
       = \operatorname{id}_{\widetilde F/J} i,\\
   (u v) i' &= u i = i'
       = \operatorname{id}_{\widetilde Y'} i'.
\end{aligned}
\]
It follows from the universal properties that
$v u=\operatorname{id}_{\widetilde F/J}$ and
$u v=\operatorname{id}_{\widetilde Y'}$. Thus $u$ is an isomorphism. This proves the uniqueness of $(\widetilde F/J,i)$.
\end{proof}

Fix a localization $(S^{-1}_{\circ}\widetilde Z,i_S)$ given by Theorem~\mref{lzb}. We denote its augmentation by $\varepsilon_{\mathrm{loc}}$ and abbreviate
\begin{equation}\mlabel{locnotation}
 \widetilde L:=S^{-1}_{\circ}\widetilde Z,\quad L:=\ker\varepsilon_{\mathrm{loc}}.
\end{equation}
The unit and augmentation give the canonical decomposition $\widetilde L=\bfk1\oplus L$.

\begin{prop}\mlabel{compat}
There is a unique homomorphism of augmented unital commutative algebras
\begin{equation}\mlabel{commcomparisonmap}
   \alpha_{\widetilde Z,S}:S^{-1}\widetilde Z_*
   \longrightarrow (S^{-1}_{\circ}\widetilde Z)_*
\end{equation}
satisfying $\alpha_{\widetilde Z,S} \ell_S=(i_S)_*$, called the {\bf commutative comparison homomorphism}. Thus Diagram~\meqref{introlocalization} commutes. It is an isomorphism if and only if $((S^{-1}_{\circ}\widetilde Z)_*,(i_S)_*)$ satisfies the ordinary localization universal property of $\widetilde Z_*$ at $S$.
\end{prop}

\begin{proof}
Since $(i_S)_*$ inverts $S$, it extends uniquely to an algebra homomorphism $\alpha_{\widetilde Z,S}$ given by
$$  \alpha_{\widetilde Z,S}:S^{-1}\widetilde Z_*
   \longrightarrow (S^{-1}_{\circ}\widetilde Z)_*, \quad
    \alpha_{\widetilde Z,S}(a/s):=i_S(a)*i_S(s)^{*-1}.
$$
The augmentation of this element is $\varepsilon_{\widetilde Z}(a)/\varepsilon_{\widetilde Z}(s)$. If the pair $((S^{-1}_{\circ}\widetilde Z)_*,(i_S)_*)$ also satisfies the ordinary localization property, then $\ell_S$ factors uniquely through $(i_S)_*$. The resulting homomorphism is the inverse of $\alpha_{\widetilde Z,S}$ by the uniqueness in the two universal properties. Conversely, if $\alpha_{\widetilde Z,S}$ is an isomorphism, then $\alpha_{\widetilde Z,S} \ell_S=(i_S)_*$  implies that $((S^{-1}_{\circ}\widetilde Z)_*,(i_S)_*)$ is the ordinary localization of $\widetilde Z_{\ast}$ at $S.$ This completes the proof.
\end{proof}

As can be seen in their proofs, Theorem~\mref{lzb} and Proposition~\mref{compat} hold over an arbitrary field. The conclusion can be made stronger over a field of positive characteristic.

\begin{prop}\mlabel{loglimitation}
In this proposition, assume that $\operatorname{char}\bfk=p>0$. Let $\widetilde Z=\bfk1\oplus Z$ be an augmented Zinbiel algebra and let $S\subseteq\widetilde Z_*$ be a multiplicative subset with $\varepsilon_{\widetilde Z}(S)\subseteq\bfk^\times$. Then $i_S$ is an isomorphism of augmented Zinbiel algebras, and $\ell_S$ and $\alpha_{\widetilde Z,S}$ are isomorphisms of augmented unital commutative algebras.
\end{prop}

\begin{proof}
For $z\in Z$, recursively define $z_1:=z$ and $z_{n+1}:=z\circ_Z z_n$. By the divided-power identity $z^{*n}=n!z_n$ \mcite[Proposition~3.3]{Dokas10}, we have $z^{*p}=0$.

For $s=\beta1+z$ with $\beta=\varepsilon_{\widetilde Z}(s)\ne0$, by the binomial formula in characteristic $p$, we have $s^{*p}=\beta^p1+z^{*p}=\beta^p1$. Thus $s$ has the inverse $\beta^{-p}s^{*(p-1)}$. Since $S$ consists of units in $\widetilde Z_*$, the identity homomorphisms
of $\widetilde Z$ and $\widetilde Z_*$ factor through $i_S$ and
$\ell_S$, respectively. It follows from uniqueness in the two universal properties
 that the resulting homomorphisms are inverses to $i_S$ and $\ell_S$.
Since $\alpha_{\widetilde Z,S} \ell_S=(i_S)_*$,
we have
$   \alpha_{\widetilde Z,S}=(i_S)_* \ell_S^{-1}.$
Therefore, $\alpha_{\widetilde Z,S}$ is an isomorphism.
\end{proof}

\subsection{Functoriality and adjunction}\mlabel{functorial}

Let $\mathbf{AugZin}_{\mathrm{loc}}$ denote the category whose objects are the Zinbiel localization pairs $(\widetilde Z,S)$ in Definition~\mref{localizationdef} and whose homomorphisms $f:(\widetilde Z,S)\to(\widetilde W,T)$ are augmented Zinbiel algebra homomorphisms $f:\widetilde Z\to\widetilde W$ such that $f(S)\subseteq T$.

Ordinary localization defines the functor $\mathcal L_*:\mathbf{AugZin}_{\mathrm{loc}}\to\mathbf{AugCAlg}$, given on objects by $(\widetilde Z,S)\mapsto S^{-1}\widetilde Z_*$ and on homomorphisms by $f\mapsto S^{-1}f_*$. The identity and composition laws follow from the universal property of ordinary localization.

\begin{prop}\mlabel{locadjunction}
The Zinbiel algebra localization defines a functor $\mathcal L_\circ:\mathbf{AugZin}_{\mathrm{loc}}\to\mathbf{AugZin}$, which is the left adjoint to the fully faithful functor $$\mathcal U:\mathbf{AugZin}\to\mathbf{AugZin}_{\mathrm{loc}}, \quad \mathcal U(\widetilde Y):=(\widetilde Y,\widetilde Y_*^\times).$$ 
The image of $\mathcal U$ is a reflective subcategory of $\mathbf{AugZin}_{\mathrm{loc}}$. The commutative comparison homomorphisms form a natural transformation $\alpha:\mathcal L_*\Longrightarrow\Sigma\mathcal L_\circ$.  
\end{prop}
\begin{proof}
For a homomorphism $f:(\widetilde Z,S)\to(\widetilde W,T)$, since $i_T f$ inverts $S$, it extends uniquely to a homomorphism $S^{-1}_{\circ}f:S^{-1}_{\circ}\widetilde Z\to T^{-1}_{\circ}\widetilde W$ satisfying $(S^{-1}_{\circ}f) i_S=i_T f$. The uniqueness implies the identity and composition laws, so $\mathcal L_\circ(\widetilde Z,S):=S^{-1}_\circ\widetilde Z$ and $\mathcal L_\circ(f):=S^{-1}_\circ f$ define a functor. The augmentation sends the units to $\bfk^\times$. So $\mathcal U(\widetilde Y)$ is an object of $\mathbf{AugZin}_{\mathrm{loc}}$. Since an augmented Zinbiel algebra homomorphism preserves units of the sub-adjacent algebra, $\mathcal U$ acts on the homomorphisms by $f\mapsto f$ and is fully faithful. A homomorphism $(\widetilde Z,S)\to\mathcal U(\widetilde Y)$ is just an augmented Zinbiel algebra homomorphism that sends $S$ to units. Hence by Definition~\mref{localizationdef}, we obtain the bijection
\begin{equation}\mlabel{homlocalization}
 \operatorname{Hom}_{\mathbf{AugZin}}(\mathcal L_\circ(\widetilde Z,S),\widetilde Y)
 \cong \operatorname{Hom}_{\mathbf{AugZin}_{\mathrm{loc}}}((\widetilde Z,S),\mathcal U(\widetilde Y)).
\end{equation}
Furthermore, the bijection $h\mapsto h i_S$ commutes with postcomposing in $\widetilde Y$ and with precomposing in $(\widetilde Z,S)$ by the defining equality for $S^{-1}_{\circ}f$. Thus $\mathcal L_{\circ}\dashv\mathcal U$, and the image of $\mathcal U$ is reflective.

For $\alpha$, the induced ordinary localization homomorphism $S^{-1}f_*:S^{-1}\widetilde Z_*\to T^{-1}\widetilde W_*$ sends $a/s$ to $f_*(a)/f_*(s)$. The two sides of
\begin{equation}\mlabel{comparisonnatural}
   (S^{-1}_{\circ}f)_* \alpha_{\widetilde Z,S}
   =\alpha_{\widetilde W,T} S^{-1}f_*
\end{equation}
agree after composition with $\ell_S$, since both compositions equal $(i_T)_* f_*$. Then the uniqueness of ordinary localization proves Eq.~\meqref{comparisonnatural}.
\end{proof}

When $\alpha_{\widetilde Z,S}$ and $\alpha_{\widetilde W,T}$ are isomorphisms, $(S^{-1}_{\circ}f)_*$ identifies with the ordinary localized homomorphism. For the categorical localization and adjunction viewpoints, see \mcite{GZ67,MacLane98}.

\section{Comparison with ordinary localization}\mlabel{construction}

In characteristic zero, we study the commutative comparison homomorphism in Diagram~\meqref{introlocalization}. The right enveloping adjunction in Diagram~\meqref{introrelationsunital} gives quotient and pushout constructions of the Zinbiel localization. We then establish injectivity of the comparison homomorphism for free Zinbiel algebras and provide a nonfree example where it fails.

\subsection{Universal enveloping Zinbiel algebras}\mlabel{augmented}

Let $(A,\varepsilon_A)$ be an augmented unital commutative algebra. Write $\overline A:=\ker\varepsilon_A$, so that $A=\bfk1_A\oplus\overline A$. The free augmented Zinbiel algebra on $\overline A$ is $\widetilde F_{\mathrm{Zin}}(\overline A):=\bfk1_F\oplus F_{\mathrm{Zin}}(\overline A)$. Define the linear map
\[
   \iota_A:A\longrightarrow\widetilde F_{\mathrm{Zin}}(\overline A),
   \quad \lambda1_A+a\longmapsto\lambda1_F+a,\quad \lambda\in\bfk,\ a\in\overline A.
\]
If a linear map $A\to\widetilde Y$ preserves the unit and the augmentation, then its restriction to $\overline A$ takes values in $Y$. By Proposition~\mref{ufz}, it extends uniquely to an augmented Zinbiel algebra homomorphism from $\widetilde F_{\mathrm{Zin}}(\overline A)$ to $\widetilde Y$.

Dokas constructed the enveloping Zinbiel algebra of a commutative algebra with divided powers \mcite[Definition~4.1 and Proposition~4.2]{Dokas10}. We start with an augmented commutative algebra $(A,\varepsilon_A)$ and algebra homomorphisms that preserve augmentations. 

A {\bf universal enveloping augmented Zinbiel algebra} of $(A,\varepsilon_A)$ is an augmented Zinbiel algebra $U_{\mathrm{Zin}}(A)$ together with an augmented algebra homomorphism $\eta_A:A\to U_{\mathrm{Zin}}(A)_*$ such that composition with $\eta_A$ induces a natural bijection
\[
   \operatorname{Hom}_{\mathbf{AugZin}}(U_{\mathrm{Zin}}(A),\widetilde Y)
   \cong\operatorname{Hom}_{\mathbf{AugCAlg}}(A,\widetilde Y_*).
\]

\begin{prop}\mlabel{uzb}
Let $J_A$ be the Zinbiel ideal of $\widetilde F_{\mathrm{Zin}}(\overline A)$ generated by $\iota_A(xy)-\iota_A(x)*_F\iota_A(y)$ for $x,y\in\overline A$. Then
\[
   U_{\mathrm{Zin}}(A)\cong\widetilde F_{\mathrm{Zin}}(\overline A)/J_A.
\]
\end{prop}

\begin{proof}
Let $p:\widetilde F_{\mathrm{Zin}}(\overline A)\to Q:=\widetilde F_{\mathrm{Zin}}(\overline A)/J_A$ be the quotient homomorphism and let $\eta_A:=p \iota_A$. Since the generators of $J_A$ lie in the augmentation ideal, $Q$ inherits the unit and the augmentation. For $\bar x,\bar y\in\overline A$, by the defining relation, we obtain $\eta_A(\bar x \bar y)=\eta_A(\bar x)*\eta_A(\bar y)$. It follows that $\eta_A(xy)=\eta_A(x)\ast\eta_A(y)$ for any $x,y\in A.$

Let $h:A\to\widetilde Y_*$ be an augmented algebra homomorphism. It follows from Proposition~\mref{ufz} that there is a unique augmented Zinbiel algebra homomorphism $\widehat h:\widetilde F_{\mathrm{Zin}}(\overline A)\to\widetilde Y$ such that $\widehat h \iota_A=h$. For $x,y\in\overline A$, we have
\[
  \widehat h\bigl(\iota_A(xy)-\iota_A(x)*_F\iota_A(y)\bigr)
       =h(xy)-h(x)*h(y)=0.
\]
Since $\widehat h$ vanishes on $J_A$, it induces an augmented
Zinbiel algebra homomorphism $\overline h:Q\to\widetilde Y$ with
$\overline h p=\widehat h$. Because $\eta_A=p \iota_A$, we have
\[
  \overline h \eta_A
  =\overline h p \iota_A
  =\widehat h \iota_A
  =h.
\]

Suppose $g:Q\to\widetilde Y$ is another augmented Zinbiel algebra homomorphism
satisfying $g \eta_A=h$. Then
\[
  (g p)(\iota_A(a))
  =g(\eta_A(a))
  =h(a)
  =\widehat h(\iota_A(a)), \quad a\in A.
\]
In particular, $(g p) \iota_A=h$. By the uniqueness
in Proposition~\mref{ufz}, $g p=\widehat h=\overline h p$.
Now take any $q\in Q$. Since $p$ is surjective, 
$q=p(u)$ for some $u\in\widetilde F_{\mathrm{Zin}}(\overline A)$.
Then
$$  g(q)=(g p)(u)=(\overline h p)(u)=\overline h(q).
$$
Hence $g=\overline h$.
\end{proof}

Furthermore, for an augmented algebra homomorphism $v:A\to B$, the induced Zinbiel algebra homomorphism $U_{\mathrm{Zin}}(v)$ is characterized by
\[
  U_{\mathrm{Zin}}(v)_* \eta_A=\eta_B v.
\]
The uniqueness in the universal property of $U_{\mathrm{Zin}}(v)$ implies that these homomorphisms preserve identities and composition. Thus $U_{\mathrm{Zin}}$ is left adjoint to the functor $\Sigma:\widetilde Y\mapsto\widetilde Y_*$.

For a multiplicative subset $S\subseteq A$ with $\varepsilon_A(S)\subseteq\bfk^\times$, an augmented algebra homomorphism $A\to\widetilde Y_*$ sending $S$ to units factors uniquely through $S^{-1}A$. By the enveloping adjunction, the resulting homomorphism corresponds to a unique augmented Zinbiel algebra homomorphism $U_{\mathrm{Zin}}(S^{-1}A)\to\widetilde Y$.
The universal enveloping Zinbiel algebra of $\bfk[t]$ is the free object on one generator.

\begin{prop}\mlabel{polyenvelope}
Equip $\bfk[t]$ with the augmentation
$$  \varepsilon_0:\bfk[t]\longrightarrow\bfk,
  \quad f(t)\longmapsto f(0).
$$ 
Then there is a unique augmented Zinbiel algebra isomorphism
\[
  \Phi:U_{\mathrm{Zin}}(\bfk[t])
  \longrightarrow \widetilde F_{\mathrm{Zin}}(\bfk x)
\]
 such that $\Phi(\eta_{\bfk[t]}(t^n))=n!x^{\otimes n}$ for $n\ge1$.
\end{prop}

\begin{proof}
Let
$ j:\bfk[t]\longrightarrow\widetilde F_{\mathrm{Zin}}(\bfk x)_*
$
be the augmented algebra homomorphism determined by $j(t)=x$.
Let $\widetilde Y=\bfk 1\oplus Y$ be an augmented Zinbiel algebra and let
$h:\bfk[t]\to\widetilde Y_*$ be an augmented algebra homomorphism.
Since $h(t)\in Y$, by Proposition~\mref{ufz}, there is a unique augmented Zinbiel algebra homomorphism
$
 f:\widetilde F_{\mathrm{Zin}}(\bfk x)\longrightarrow\widetilde Y
$
such that $f(x)=h(t)$. Since
$
 (f_* j)(t)=f(x)=h(t),
$
we have $f_* j=h$. Conversely, any augmented Zinbiel algebra homomorphism $f$ satisfying $f_* j=h$ must satisfy $f(x)=h(t)$, and hence is unique.

Thus $\widetilde F_{\mathrm{Zin}}(\bfk x)$, together with $j$, satisfies the universal property of $U_{\mathrm{Zin}}(\bfk[t])$. Hence there is a unique augmented Zinbiel algebra isomorphism
$$ \Phi:U_{\mathrm{Zin}}(\bfk[t])\longrightarrow\widetilde F_{\mathrm{Zin}}(\bfk x)
$$
satisfying $\Phi_* \eta_{\bfk[t]}=j$. By the shuffle product formula,
$
 \Phi(\eta_{\bfk[t]}(t^n))=j(t^n)=x^{*n}=n!x^{\otimes n}.
$
\end{proof}

\subsection{Quotient and pushout constructions}\mlabel{generallocalization}

Let $\widetilde Z$ be an augmented Zinbiel algebra and let $S\subseteq\widetilde Z_*$ be a multiplicative subset with $\varepsilon_{\widetilde Z}(S)\subseteq\bfk^\times$.  Let $A_S:=S^{-1}\widetilde Z_*$ be the ordinary localization, with the localization homomorphism $\ell_S:\widetilde Z_*\to A_S$. Also, denote $\overline A_S:=\ker\varepsilon_{A_S}$.

Let $K_S$ be the Zinbiel ideal of $U_{\mathrm{Zin}}(A_S)$ generated by the elements
\begin{equation}\mlabel{KSrelations}
   \eta_{A_S}(\ell_S(a\circ_Z b))
   -\eta_{A_S}(\ell_S(a))\circ\eta_{A_S}(\ell_S(b)),
   \quad a,b\in Z.
\end{equation}
The homomorphisms $\ell_S$ and $\eta_{A_S}$ preserve augmentations. Thus the generators of $K_S$ lie in the augmentation ideal of $U_{\mathrm{Zin}}(A_S)_*$. Hence $K_S$ is contained in this augmentation ideal, and the quotient inherits the unit and augmentation.

\begin{theorem}\mlabel{envelopequotient}
There is a canonical isomorphism
\begin{equation}\mlabel{envelopeformula}
   S^{-1}_{\circ}\widetilde Z
   \cong U_{\mathrm{Zin}}(S^{-1}\widetilde Z_*)/K_S.
\end{equation}
\end{theorem}

\begin{proof}
With $\widetilde L$ as in Eq.~\meqref{locnotation}, let $p:U_{\mathrm{Zin}}(A_S)\to Q:=U_{\mathrm{Zin}}(A_S)/K_S$ be the quotient homomorphism, and write $\tau:=p_* \eta_{A_S}:A_S\to Q_*$. By Eq.~\meqref{KSrelations}, we have 
\[
   \tau(\ell_S(a\circ_Z b))=\tau(\ell_S(a))\circ\tau(\ell_S(b)), \quad a, b\in Z.
\]
Thus $\tau \ell_S$ defines an augmented Zinbiel algebra homomorphism $\widetilde Z\to Q$. Since $\tau \ell_S$ sends $s\in S$ to a unit with inverse $\tau(\ell_S(s)^{-1})$, by Theorem~\mref{lzb}, there is a unique augmented Zinbiel algebra homomorphism $g:\widetilde L\to Q$ with $g i_S=\tau \ell_S$.

Conversely, the commutative comparison homomorphism $\alpha_{\widetilde Z,S}:A_S\to \widetilde L_*$ extends to an augmented Zinbiel algebra homomorphism $h:U_{\mathrm{Zin}}(A_S)\to \widetilde L$ with $h_* \eta_{A_S}=\alpha_{\widetilde Z,S}$. Since $\alpha_{\widetilde Z,S} \ell_S=(i_S)_*$, the image under $h$ of each generator in Eq.~\meqref{KSrelations} is
\[
    i_S(a\circ_Z b)-i_S(a)\circ i_S(b)=0.
\]
Hence $h$ induces $\bar h:Q\to \widetilde L$ with $\bar h_* \tau=\alpha_{\widetilde Z,S}$. Since $\bar h g i_S=i_S$, $\bar h g=\operatorname{id}_{\widetilde L}$ by the universal property of the localization. To prove the other equality, observe that $g_* \alpha_{\widetilde Z,S}$ and $\tau$ agree after composition with $\ell_S$ and hence agree on $A_S$ by the universal property of ordinary localization. Thus
\[
  (g \bar h p)_* \eta_{A_S}=g_* \alpha_{\widetilde Z,S}=\tau=p_* \eta_{A_S}.
\]
By the universal property of $U_{\mathrm{Zin}}(A_S)$, we have $g \bar h p=p$. Since $p$ is surjective, we have $g \bar h=\operatorname{id}_Q$. This completes the proof.
\end{proof}

Note that the ideal $K_S$ need not be zero. For example, let $Z$ have basis $x,y,z$ with $x\circ y=z$, $y\circ x=-z$, and all other products zero. Then all triple products vanish, and so the Zinbiel identity holds. Its symmetrization is zero. Take $S=\{1\}$, and let $Y$ be the vector space  spanned by $x,y,z$ with the zero Zinbiel product. By the universal property of the enveloping Zinbiel algebra,
the identity homomorphism $\widetilde Z_\ast\to\widetilde Y_\ast$
induces an augmented Zinbiel algebra homomorphism
$U_{\mathrm{Zin}}(\widetilde Z_\ast)\to\widetilde Y$. It sends $\eta_{\widetilde Z_*}(z)-\eta_{\widetilde Z_*}(x)\circ\eta_{\widetilde Z_*}(y)$ to $z\ne0$, so $K_{\{1\}}\ne0$.

\begin{prop}\mlabel{pushoutlocalization}
Let $\epsilon_{\widetilde Z}:U_{\mathrm{Zin}}(\widetilde Z_*)\to\widetilde Z$ be the counit corresponding to the identity homomorphism of $\widetilde Z_*$. With $\widetilde L$ as in Eq.~\meqref{locnotation}, let $\kappa:U_{\mathrm{Zin}}(A_S)\to \widetilde L$ be the augmented Zinbiel algebra homomorphism corresponding, under the adjunction $U_{\mathrm{Zin}}\dashv\Sigma$, to the commutative comparison homomorphism $\alpha_{\widetilde Z,S}:A_S\to \widetilde L_*$. Then the square
\[
\begin{CD}
U_{\mathrm{Zin}}(\widetilde Z_*) @>{U_{\mathrm{Zin}}(\ell_S)}>> U_{\mathrm{Zin}}(S^{-1}\widetilde Z_*)\\
@V{\epsilon_{\widetilde Z}}VV @VV{\kappa}V\\
\widetilde Z @>{i_S}>> S^{-1}_{\circ}\widetilde Z
\end{CD}
\]
is a pushout in $\mathbf{AugZin}$. Equivalently, we have the coproduct
\[
   S^{-1}_{\circ}\widetilde Z
   \cong\widetilde Z\amalg_{U_{\mathrm{Zin}}(\widetilde Z_*)}
   U_{\mathrm{Zin}}(S^{-1}\widetilde Z_*).
\]
\end{prop}

\begin{proof}
The two composites $U_{\mathrm{Zin}}(\widetilde Z_*)\to \widetilde L$ correspond under the adjunction $U_{\mathrm{Zin}}\dashv\Sigma$ to the same augmented algebra homomorphism $(i_S)_*:\widetilde Z_*\to \widetilde L_*$. Thus the displayed square commutes.

Let $f:\widetilde Z\to\widetilde Y$ and $g:U_{\mathrm{Zin}}(A_S)\to\widetilde Y$ be augmented Zinbiel algebra homomorphisms satisfying $g U_{\mathrm{Zin}}(\ell_S)=f \epsilon_{\widetilde Z}$. For $\overline g:=g_* \eta_{A_S}:A_S\to\widetilde Y_*$, we have
\[
  \overline g \ell_S
     =g_* U_{\mathrm{Zin}}(\ell_S)_* \eta_{\widetilde Z_*}
     =f_* (\epsilon_{\widetilde Z})_* \eta_{\widetilde Z_*}
     =f_*,
\]
where the last equality is the defining property of the counit. Thus $f(s)=\overline g(\ell_S(s))$ is invertible for every $s\in S$. By Definition~\mref{localizationdef}, there is a unique augmented Zinbiel algebra homomorphism $h:\widetilde L\to\widetilde Y$ with $h i_S=f$.

Both $h_* \alpha_{\widetilde Z,S}$ and $\overline g$ extend $f_*$ along $\ell_S$, so they agree by the universal property of $A_S$. Hence
\[
 (h \kappa)_* \eta_{A_S}
   =h_* \alpha_{\widetilde Z,S}
   =\overline g=g_* \eta_{A_S}.
\]
By the universal property of $U_{\mathrm{Zin}}(A_S)$, we have $h \kappa=g$. The uniqueness follows from $h i_S=f$. This completes the proof.
\end{proof}

\begin{coro}\mlabel{rankoneenvelope}
Let $\widetilde Z=\widetilde F_{\mathrm{Zin}}(\bfk x)$ and let $S$ be any admissible multiplicative subset of $\widetilde Z_*$. Then $K_S=0$ and the homomorphism $\kappa$ of Proposition~\mref{pushoutlocalization} is an isomorphism.
\end{coro}
\begin{proof}
The divided-power identity $x^{*n}=n!x^{\otimes n}$ implies that $\widetilde Z_*$ is the polynomial algebra on $x$ with augmentation $x\mapsto0$. By Proposition~\mref{polyenvelope}, the counit $\epsilon_{\widetilde Z}$ is an isomorphism. The pushout of Proposition~\mref{pushoutlocalization} implies that $\kappa$ is an isomorphism. By Theorem~\mref{envelopequotient}, $\ker\kappa=K_S$, so $K_S=0$.
\end{proof}

Using the defining relations of $U_{\mathrm{Zin}}(A_S)$ and Eq.~\meqref{KSrelations}, we obtain the following presentation, in which the inversion relations are already imposed in $A_S$. Let $I_S$ be the Zinbiel ideal of $\widetilde F_{\mathrm{Zin}}(\overline A_S)$ generated by
\begin{align*}
&\iota_{A_S}(uv)-\iota_{A_S}(u)*_F\iota_{A_S}(v),\quad u,v\in\overline A_S,\\
&\iota_{A_S}(\ell_S(a\circ_Zb))-\iota_{A_S}(\ell_S(a))\circ_F\iota_{A_S}(\ell_S(b)),\quad a,b\in Z.
\end{align*}
Both families of generators lie in the augmentation ideal $F_{\mathrm{Zin}}(\overline A_S)$. Thus $I_S$ is contained in this ideal and the corresponding quotient inherits the augmented Zinbiel algebra structure.

\begin{coro}\mlabel{freequotient}
With the above notation, we have
\[
   S^{-1}_{\circ}\widetilde Z\cong\widetilde F_{\mathrm{Zin}}(\overline A_S)/I_S.
\]
Let $q:\widetilde F_{\mathrm{Zin}}(\overline A_S)\to S^{-1}_{\circ}\widetilde Z$ be the quotient homomorphism. Then as an augmented Zinbiel algebra, $S^{-1}_{\circ}\widetilde Z$ is generated by $q(\iota_{A_S}(A_S))$.
\end{coro}

\begin{proof}
Let $p:\widetilde F_{\mathrm{Zin}}(\overline A_S)\to U_{\mathrm{Zin}}(A_S)$ be the quotient homomorphism of Proposition~\mref{uzb}. The first set of generators of $I_S$ generates $J_{A_S}=\ker p$. Since $p \iota_{A_S}=\eta_{A_S}$, the images of the second set of generators under $p$ are the generators of $K_S$ in Eq.~\meqref{KSrelations}. Thus $I_S/J_{A_S}=K_S$ under $\widetilde F_{\mathrm{Zin}}(\overline A_S)/J_{A_S}\cong U_{\mathrm{Zin}}(A_S)$. By Theorem~\mref{envelopequotient} and the above description of $K_S$,
we obtain
\[
   S^{-1}_{\circ}\widetilde Z
   \cong U_{\mathrm{Zin}}(A_S)/K_S
   \cong \widetilde F_{\mathrm{Zin}}(\overline A_S)/I_S.
\] Finally, since $\iota_{A_S}(A_S)$ contains the unit and the generating space $\overline A_S$ of $F_{\mathrm{Zin}}(\overline A_S)$, its image generates the quotient, completing the proof.
\end{proof}

\subsection{Comparison homomorphism for free Zinbiel algebras}\mlabel{freegeneralization}

For a Zinbiel localization pair $(\widetilde Z,S)$, take  $\mathfrak m:=Z\subseteq\widetilde Z_*$ and consider the $\mathfrak m$-adic completion of $\widetilde Z_*$. Then an element $c1+z$ with $0\ne c\in \bfk$, $z\in\mathfrak m$ has its inverse given by the geometric series $c^{-1}\sum_{r\ge0}(-c^{-1}z)^{*r}$. This defines an algebra homomorphism $(\widetilde Z_*)_{\mathfrak m}\to\varprojlim\widetilde Z_*/\mathfrak m^n$. The map is injective if $\bigcap_n\mathfrak m^n=0$. We now use a filtration compatible with the Zinbiel product.

\begin{prop}\mlabel{freeinjective}
Let $(\widetilde Z,S)$ be a Zinbiel localization pair. Suppose that $Z$ admits a descending filtration $F^1Z=Z\supseteq F^2Z\supseteq\cdots$ satisfying the {\bf multiplicative} and {\bf separating} conditions:
\[
 (F^iZ)\circ_Z(F^jZ)\subseteq F^{i+j}Z,\qquad i,j\ge1,
 \quad \bigcap_{n\ge1}F^nZ=0.
\]
Then the commutative comparison homomorphism $\alpha_{\widetilde Z,S}$ is injective. For a vector space $V$ and an admissible multiplicative subset $S\subseteq\operatorname{Sh}(V)$, the commutative comparison homomorphism
\[
 \alpha_{V,S}:S^{-1}\operatorname{Sh}(V)
 \longrightarrow (S^{-1}_{\circ}\widetilde F_{\mathrm{Zin}}(V))_*
\]
is injective.
\end{prop}

\begin{proof}
Since $Z=F^1Z$ and the filtration is multiplicative, each $F^nZ$ is a Zinbiel ideal. Thus the inverse limit $\widehat Z:=\varprojlim Z/F^nZ$ is a Zinbiel algebra with componentwise product. By the separating condition, the natural augmented Zinbiel algebra homomorphism $\iota:\widetilde Z\to\widetilde{\widehat Z}$ is injective. For $s=c1+z\in S$, $c\ne0$, its inverse in $(\widetilde{\widehat Z})_*$ is
\[
 \iota(s)^{*-1}=c^{-1}\sum_{r\ge0}(-c^{-1}\iota(z))^{*r}.
\]
The sum is well-defined since the terms with $r\ge n$ vanish modulo $F^nZ$ for each $n\geq 1$. By the two localization universal properties we have homomorphisms
\[
 j:S^{-1}\widetilde Z_*\to(\widetilde{\widehat Z})_*,\quad
 \rho:S^{-1}_{\circ}\widetilde Z\to\widetilde{\widehat Z},
 \quad j \ell_S=\iota_*=\rho_* (i_S)_*.
\]
If $j(a/s)=0$, then $\iota_*(a)=j(s/1)j(a/s)=0$, and so $a=0$. Thus $j$ is injective. Since $\rho_* \alpha_{\widetilde Z,S}$ and $j$ agree on $\widetilde Z_*$, it follows from the universal property of the ordinary localization that $\rho_* \alpha_{\widetilde Z,S}=j$. Hence $\alpha_{\widetilde Z,S}$ is injective.

For $Z=F_{\mathrm{Zin}}(V)$, take $F^nZ:=\bigoplus_{r\ge n}V^{\otimes r}$, $n\ge1$. Since the half-shuffle product adds tensor degrees, this filtration satisfies both hypotheses of the first assertion. Hence $\alpha_{V,S}$ is injective.
\end{proof}

We next determine the localization in the case of the free object on one generator. Recall the divided-power realization of the free one-generator Zinbiel algebra \mcite{Dokas10,Lod95}. Let $Z:=F_{\mathrm{Zin}}(\bfk x)=T^+(\bfk x)$ and write $u_n:=x^{\otimes n}$ for $n\ge1$. By the shuffle properties, we obtain
\begin{equation}\mlabel{onegenshuffle}
   u_m\circ u_n=\binom{m+n-1}{n}u_{m+n},
   \quad u_m*u_n=\binom{m+n}{m}u_{m+n}.
\end{equation}
Thus the sub-adjacent algebra of $\widetilde Z$ is isomorphic to $\bfk[t]$ under the linear map
\begin{equation}\mlabel{shufflepolyid}
   1\longmapsto1,\quad u_n\longmapsto\frac{t^n}{n!}.
\end{equation}

Consider the {\bf formal integration with zero constant term}
\[
 I:\bfk[[t]]\longrightarrow t\bfk[[t]],\quad
 I\left(\sum_{n\ge0}a_nt^n\right):=\sum_{n\ge0}\frac{a_n}{n+1}t^{n+1}.
\]
Thus $(I(f))'=f$ and $I(F')=F-F(0)$.
For $F\in t\bfk[t]$ and $G\in\bfk[t]$, the half-shuffle takes the form 
\begin{equation}\mlabel{integralhalfshuffle}
   F\circ G=I(F'G).
\end{equation}
  
Taking $F=t^m/m!$ and $G=t^n/n!$ with $m,n\ge1$, then both sides have coefficient $1/((m-1)!\,n!\,(m+n))$ at $t^{m+n}$, with the case $G=1$ follows from $I(F')=F$. We now determine the Zinbiel localization at the powers of $1+x$. For this multiplicative set $S$, the ordinary localization is $S^{-1}\widetilde Z_*\cong\bfk[t,(1+t)^{-1}]$.

Take the power series $\log(1+t):=\sum_{n\ge1}(-1)^{n-1}t^n/n$ in $\bfk[[t]]$ and consider the subalgebra $\bfk[t,(1+t)^{-1},\log(1+t)]\subseteq\bfk[[t]].$

\begin{theorem}\mlabel{logstrict}
Let $Z=F_{\mathrm{Zin}}(\bfk x)$ and let $S$ be the multiplicative subset generated by $1+x$ in $\widetilde Z_*$. Then the following statements hold.
\begin{enumerate}
\item \mlabel{i:log0} The subspace $\bfk[t,(1+t)^{-1},\log(1+t)]$ is an augmented Zinbiel algebra with the distinguished element $1$, the augmentation given by the evaluation at $t=0$, and the product 
$$F\circ G:=I(F'G)$$ 
on its augmentation ideal.
\item \mlabel{i:log1}
The assignment $x\mapsto t$ induces an isomorphism of augmented Zinbiel algebras
\[
 \rho:S^{-1}_{\circ}\widetilde Z\xrightarrow{\ \cong\ }\bfk[t,(1+t)^{-1},\log(1+t)]\subseteq\bfk[[t]].
\]
\item \mlabel{i:log2}
Under the identification $S^{-1}\widetilde Z_*\cong\bfk[t,(1+t)^{-1}]$, the composite $\rho_* \alpha_{\widetilde Z,S}$ is the inclusion, and
\[
 \rho\bigl(i_S(x)\circ i_S(1+x)^{*-1}\bigr)=\log(1+t).
\]
The logarithm is transcendental over $\bfk(t)$; hence $i_S(x)\circ i_S(1+x)^{*-1}$ does not belong to the image of $\alpha_{\widetilde Z,S}$.
\end{enumerate}
\end{theorem}

\begin{proof}
In the proof, we will use the abbreviations 
$$q:=1+t, \quad u:=\log(1+t),\quad B:=\bfk[q,q^{-1},u].$$ 

(\mref{i:log0}) We first note that $u$ is transcendental over $\bfk(q)$ and that $B$ is closed under differentiation and formal integration. Thus $B$ is a polynomial algebra in $u$ over $\bfk[q,q^{-1}]$. The corresponding results for $\bfk=\mathbb{C}$ have been obtained in \mcite[Lemmas~3.1 and~3.2]{GZ08} and the same proof carries over in the general case. 

Next, for $n\in\mathbb Z$ and $p\in\bfk[U]$, we have
$$   \bigl(q^np(u)\bigr)'=q^{n-1}\bigl(np(u)+p'(u)\bigr)\in B.
$$
For $d\geq 0$, let $\bfk[U]_{\le d}\subseteq \bfk[U]$ denote the subspace of polynomials
with degrees less or equal $d$. Then for $n\ne0$, the linear endomorphism $p\mapsto np+p'$ of $\bfk[U]_{\le d}$
is triangular with respect to the basis
$1,U,\ldots,U^d$, with all diagonal entries equal
to $n$, and hence is invertible. For $n=0$, polynomial differentiation is surjective in characteristic zero. Thus for every $r\in\bfk[U]$, choose $p\in\bfk[U]$ such that $np+p'=r$. Then
$
 I\bigl(q^{n-1}r(u)\bigr)=q^np(u)-p(0)$ is in $B$
since $q(0)=1$ and $u(0)=0$. Since these integrands span $B$, we obtain $I(B)\subseteq B$.

Let $B^+:=\ker\varepsilon_0$, where $\varepsilon_0$ is the evaluation map at $t=0$ on $B$. For $F,G,H\in B^+$, the product $F\circ G:=I(F'G)$ on $B^+$ satisfies
\begin{align*}
 G\circ H+H\circ G&=I((GH)')=GH,\\
 (F\circ G)\circ H&=I\bigl((I(F'G))'H\bigr)=I(F'GH)
 =F\circ(G\circ H+H\circ G).
\end{align*}
Thus $B$ is an augmented Zinbiel algebra, and $B_*$ has the usual multiplication. This proves (\mref{i:log0}).

(\mref{i:log1}) Let $j:\widetilde Z\to B$ be the augmented Zinbiel
algebra homomorphism induced by $x\mapsto t$.
Since $j(1+x)=q$ is invertible in $B_*$, the
homomorphism $j$ inverts $S$. We will show that $(B,j)$
satisfies the desired universal property.
Since $I(F')=F$ for $F\in B^+$, the extended right
action is given by
\[
 F\circ G=I(F'G),\quad F\in B^+,\ G\in B.
\]
In particular, $t\circ q^{-1}=u$.

Let $f:\widetilde Z\to\widetilde Y=\bfk1\oplus Y$ be an $S$-inverting augmented Zinbiel algebra homomorphism and set $y:=f(x)$. Since $B_*=\bfk[q,q^{-1},u]$ is a Laurent polynomial algebra in $q$ with a polynomial generator $u$, and $1+y$ is a unit in $\widetilde Y_*$, there is a unique augmented algebra homomorphism $h:B_*\to\widetilde Y_*$ such that
$$ h(q)=1+y,\quad h(u)=y\circ(1+y)^{*-1}.
$$
To show that $h$ preserves the Zinbiel product, regard $Y$ as a right $B_*$-module via $h$ and the action $m\cdot a:=m\circ a$ of $\widetilde Y_*$ on $Y$. The projection $$d:\widetilde Y_*\to Y, \quad c1+m\mapsto m,$$ 
is a derivation for this latter action: for $a,b\in Y$ the Leibniz rule is the symmetrization identity, and it extends by bilinearity to the unitalization. See also \mcite[Eq.~(16) and Lemma~4.5]{Lemay25}.

The linear maps $dh:B_*\to Y$ and
\[
 \partial_h:B_*\to Y,\quad F\mapsto y\cdot h(F'),
\]
are derivations, since
\[
 y\cdot h((FG)')=(y\cdot h(F'))\cdot h(G)+(y\cdot h(G'))\cdot h(F).
\]
The two derivations agree on $q$ and $u$ with respective values $y$ and $y\circ(1+y)^{*-1}$, since $q'=1$ and $u'=q^{-1}$. Then the Leibniz rule on $qq^{-1}=1$ determines the value on $q^{-1}$. Hence $dh=\partial_h$ on $B_*$. For $F,G\in B^+$, it follows that
$$
 h(F\circ G)=d(h(F\circ G))=y\cdot h((F\circ G)')=y\cdot h(F'G)=(y\cdot h(F'))\cdot h(G)=h(F)\circ h(G).
$$
Thus $h$ is an augmented Zinbiel algebra homomorphism. Since
$h(t)=y=f(x)$, the homomorphisms $hj$ and $f$ agree on the free
generator $x$. Hence $hj=f$ by freeness. Conversely, any augmented
Zinbiel algebra homomorphism extending $f$ along $j$ must send
$q$ to $1+y$ and $u=t\circ q^{-1}$ to $y\circ(1+y)^{*-1}$.
These values determine the homomorphism on $B_*$. Therefore
$(B,j)$ satisfies the universal property of the Zinbiel localization,
and we obtain the isomorphism $\rho$ in (\mref{i:log1}).

(\mref{i:log2}) The composite map $\rho_*\alpha_{\widetilde Z,S}$ is the inclusion on fractions by the universal property of the ordinary localization. Since $\rho$ preserves the extended right action and the sub-adjacent product, we have
\[
 \rho(i_S(x)\circ i_S(1+x)^{*-1})=t\circ q^{-1}=I(q^{-1})=u.
\]
Then the transcendence in (\mref{i:log0}) implies that this element is not in the image of $\alpha_{\widetilde Z,S}$.
\end{proof}

Raab and Regensburger~\cite[Example~2.13]{RaabRegensburger24}
adjoin $\log u$ to $\mathbf k[u,u^{-1}]$ in order to integrate
$u^{-1}$. The assignments $u\mapsto 1+t$ and
$\log u\mapsto\log(1+t)$ define an isomorphism from their
underlying differential algebra to $B$. The evaluation in their
example is nonmultiplicative. With the integral normalized at
$t=0$, it follows from Theorem~\ref{logstrict} that $B$ together with the
half-product $\circ$ is the Zinbiel localization of
the free unital Zinbiel algebra on $x$ at the powers of $1+x$.

This one-generator calculation extends to a localization at $1+v$ in an arbitrary free Zinbiel algebra.

\begin{coro}\mlabel{freeV}
Let $v\neq 0$ be in a vector space $V$, and let $S$ be the multiplicative subset generated by $1+v$ in the shuffle algebra $\operatorname{Sh}(V)=\widetilde F_{\mathrm{Zin}}(V)_*$. Then the commutative comparison homomorphism
\[
   \alpha_{V,S}:S^{-1}\operatorname{Sh}(V)
   \longrightarrow (S^{-1}_{\circ}\widetilde F_{\mathrm{Zin}}(V))_*
\]
is injective but not surjective. In particular, the element $i_S(v)\circ i_S(1+v)^{*-1}$ is not in $\img \alpha_{V,S}.$ 
\end{coro}
\begin{proof}
The injectivity follows from Proposition~\mref{freeinjective}. Since $v\ne0$, there is a linear homomorphism $f:V\to\bfk x$ sending $v$ to $x$. By the freeness of $\widetilde F_{\mathrm{Zin}}(V)$ and $\widetilde F_{\mathrm{Zin}}(\bfk x)$, $f$ extends to an augmented Zinbiel algebra homomorphism $\pi:\widetilde F_{\mathrm{Zin}}(V)\to\widetilde F_{\mathrm{Zin}}(\bfk x)$. Let $S_1$ be generated by $1+x$. Since $\pi(1+v)=1+x$, we have $\pi_*(S)\subseteq S_1$. Thus $\pi$ induces a Zinbiel algebra homomorphism $\pi_\circ$ between the two Zinbiel localizations, and $\pi_*$ induces an algebra homomorphism $\pi_S$ between the ordinary localizations. For $a\in\operatorname{Sh}(V)$ and $s\in S$, we have
\[
  (\pi_\circ)_*\bigl(\alpha_{V,S}(a/s)\bigr)
    = i_{S_1}(\pi(a))*i_{S_1}(\pi(s))^{*-1}
    = \alpha_{\bfk x,S_1}\bigl(\pi_S(a/s)\bigr).
\]
On the other hand, $\pi_\circ$ sends $i_S(v)\circ i_S(1+v)^{*-1}$ to $i_{S_1}(x)\circ i_{S_1}(1+x)^{*-1}$. If the first element were in the image of $\alpha_{V,S}$, then the displayed equality would place the second in the image of $\alpha_{\bfk x,S_1}$, contrary to Theorem~\mref{logstrict}. This completes the proof.
\end{proof}

\subsection{Comparison homomorphisms for nonfree Zinbiel algebras}\mlabel{nonfreecomparison}

The commutative comparison homomorphism can have a nonzero kernel even when both the ordinary multiplication and the right Zinbiel action by the denominators are injective. We provide an example whose sub-adjacent algebra is a polynomial domain.

Let $A:=\bfk[q,z]$ with augmentation $\varepsilon_A(f(q,z)):=f(1,0)$, let $Z:=\ker\varepsilon_A$, and let $S$ be generated by $q$. Consider the Euler derivation
\[
 d:A\longrightarrow A,\quad d(f):=q\frac{\partial f}{\partial q}+z\frac{\partial f}{\partial z}.
\]

\begin{prop}\mlabel{regularkernel}
\begin{enumerate}
\item \mlabel{i:reg1}
Let $(q,z)$ be the ideal of $A$. The restriction $d|_Z:Z\to (q,z)$ is a linear isomorphism. The product
\[
 x\circ y:=(d|_Z)^{-1}(d(x)y),\quad x,y\in Z,
\]
defines an augmented Zinbiel algebra on $\widetilde Z:=A$ with the given augmentation, distinguished element $1$ and sub-adjacent algebra $A$. 
\item \mlabel{i:reg2}
For every $s\in S$, both multiplication by $s$ on $A$ and the linear homomorphism $Z\to Z$, $x\mapsto x\circ s$, are injective. 
\item \mlabel{i:reg3}
The commutative comparison homomorphism has kernel $z\bfk[q,q^{-1},z]$, and the Zinbiel localization is isomorphic to $\bfk[q,q^{-1},\log q]$ with the product and augmentation of Theorem~\mref{logstrict} (after the change of variable $q=1+t$).
\end{enumerate}
\end{prop}
\begin{proof}

(\mref{i:reg1}) For $m,n\geq 0$, we have $d(q^mz^n)=(m+n)q^mz^n$. Hence $\ker d=\bfk$ and $\operatorname{im}d=(q,z)$. Since $A=\bfk1\oplus Z$, the restriction $d|_Z:Z\to (q,z)$ is a linear isomorphism. Since $d(x)a\in (q,z)$ for $x\in Z$, $a\in A$, the action
$$ \circ:Z\otimes A\longrightarrow Z,\quad
 x\circ a:=(d|_Z)^{-1}(d(x)a),
$$
is well defined and its restriction to $Z\otimes Z$ is the product in (\mref{i:reg1}). For $x,y\in Z$, it follows from the Leibniz rule that
$$
 d(x\circ y+y\circ x)=d(x)y+d(y)x=d(xy).
$$
By the injectivity of $d$ on $Z$, we have $x\circ y+y\circ x=xy$. Likewise, since for $x,y,w\in Z$,
\[
 d((x\circ y)\circ w)=d(x)yw=d(x\circ(y\circ w+w\circ y)),
\]
we obtain the Zinbiel identity. Thus $A$ with its given distinguished element, augmentation $\varepsilon_A$ and product on $Z$ is an augmented Zinbiel algebra $\widetilde Z$ with the required sub-adjacent algebra. This proves (\mref{i:reg1}).

(\mref{i:reg2}) From $x\circ1=x$, the linear map $\circ:Z\otimes A\to Z$ defined above agrees with the extended right action in Eq.~\meqref{extendedrightaction}. By $A$ being an integral domain, the multiplication by $q^n$ is injective for every $n\geq 0$. Then by the identity $d(x\circ q^n)=d(x)q^n$ and the injectivity of $d|_Z$, we prove the injectivity of $x\mapsto x\circ q^n$.

(\mref{i:reg3}) First we have $d(z)=z$ and $d(q-1)=q$. Since $qz/2\in Z$ and $d(qz/2)=qz$, it follows that
\begin{equation}\mlabel{eq:obstruct}
 z\circ q=(q-1)\circ z=qz/2.
\end{equation}
Let $f:\widetilde Z\to\widetilde Y$ be an $S$-inverting augmented Zinbiel algebra homomorphism. Put $a:=f(z)$ and $b:=f(q)$. Then $a\in Y$, $\varepsilon_{\widetilde Y}(b)=1$ and $b$ is a unit for the sub-adjacent product. By Eq.~\meqref{eq:obstruct} we have $a\circ b=(b-1)\circ a$. The projection
\[
 d_Y:\widetilde Y_*\longrightarrow Y,\quad c1+y\longmapsto y,
\]
is a derivation into the right $\widetilde Y_*$-module $Y$ given by the extended right action. Indeed, on $Y$ this just means that the identity map is a derivation thanks to the symmetrized product Eq.~\meqref{zadjacent}. From the Leibniz identity on $b*b^{*-1}=1$ and $d_Y(1)=0$, we obtain
\[
 d_Y(b^{*-1})=-(b-1)\circ b^{*-2}.
\]
Using the right module identity in Eq.~\meqref{zinrightaction1129}, we calculate
$$ d_Y(a*b^{*-1})
 =a\circ b^{*-1}-(b-1)\circ(a*b^{*-2})
 =\big(a\circ b-(b-1)\circ a\big)\circ b^{*-2}=0.
$$
Since $a*b^{*-1}$ has augmentation zero, the projection is the identity on this element. Since $a*b^{*-1}=0$ and $b$ is invertible, we have $f(z)=a=0$. It follows that every such $f$ vanishes on the ordinary ideal $(z)$, because it preserves the sub-adjacent product.

Let
$$ \pi:A\longrightarrow\bfk[q],\quad
 F(q,z)\longmapsto F(q,0),
$$
and let $d_0:=q\partial/\partial q$ on $\bfk[q]$.
Equip $\bfk[q]$ with the augmentation given by
the evaluation at $q=1$ and the Zinbiel product given by
$$ F\circ G:=\int_1^q F'(w)G(w)\,dw,
 \quad F,G\in(q-1)\bfk[q].
$$
Since $\pi d=d_0\pi$, for $x\in Z$ and $a\in A$,
we have
$$ d_0(\pi(x\circ a))
 =\pi(d(x\circ a))=\pi(d(x)a)=d_0(\pi(x))\pi(a)
=d_0(\pi(x)\circ\pi(a)).
$$
As $d_0|_{(q-1)\bfk[q]}$ is injective, we obtain
$
 \pi(x\circ a)=\pi(x)\circ\pi(a).
$
Thus $\pi:\widetilde Z\to\bfk[q]$ is a surjective
augmented Zinbiel algebra homomorphism with
$\ker\pi=zA$.

Let
$$ B:=\bfk[q,q^{-1},\log q]
$$
be the augmented Zinbiel algebra in
Theorem~\mref{logstrict} with $q=1+t$, and let
$\iota:\bfk[q]\hookrightarrow B$ be the inclusion.
Since $\ker\pi=zA\subseteq\ker f$, there is a
unique augmented Zinbiel algebra homomorphism
$f_0:\bfk[q]\to\widetilde Y$ such that
$
 f=f_0\pi.
$
Since $f_0(q)=f(q)$ is invertible in
$\widetilde Y_*$, by Theorem~\mref{logstrict}
there is a unique augmented Zinbiel algebra
homomorphism $\bar f:B\to\widetilde Y$ such that
$$
 f_0=\bar f\iota,\quad f=\bar f\iota\pi.
$$
Since $(B,\iota\pi)$ satisfies the universal property of
$S^{-1}_{\circ}\widetilde Z$, we obtain the isomorphism
\[
   S^{-1}_{\circ}\widetilde Z\cong B.
\]
Under this isomorphism, the comparison
homomorphism is given by
$$ \alpha_{\widetilde Z,S}:\bfk[q,q^{-1},z]
 \longrightarrow\bfk[q,q^{-1},\log q],\quad 
 F(q,q^{-1},z)\longmapsto F(q,q^{-1},0).
$$
Since $\bfk[q,q^{-1}]\subseteq B$, we obtain
$
 \ker\alpha_{\widetilde Z,S}
 =z\bfk[q,q^{-1},z].
$
This completes the proof.
\end{proof}

Since $i_S=\alpha_{\widetilde Z,S}\ell_S$,
the injectivity of both $\ell_S$ and
$\alpha_{\widetilde Z,S}$ implies
\[
 z\circ s=0\Longrightarrow z=0,
 \quad z\in Z,\ s\in S.
\]
It follows from Proposition~\mref{regularkernel} that the
converse does not hold.

\section{Comparison with Rota-Baxter localization}\mlabel{rbsection}

We construct the Rota-Baxter comparison homomorphism in Diagram~\meqref{introrblocalization} and determine its kernel.

\subsection{Induction and Rota-Baxter envelopes}\mlabel{rbcomparison}

We relate the half-product in Eq.~\meqref{integralhalfshuffle} to the induced product in Diagram~\meqref{introrelations}. Recall that the double product of a commutative weight-zero Rota-Baxter algebra $(R,\cdot,P)$ (Section~\mref{background}) induces another Rota-Baxter algebra $(R,*_P,P)$, and $P:(R,*_P,P)\to(R,\cdot,P)$ is a Rota-Baxter algebra homomorphism \mcite[Theorem~1.1.17]{Gub}. The Zinbiel product induced by the double Rota-Baxter algebra is $a*_P P(b)=aP^2(b)+P(a)P(b)$. By the Rota-Baxter identity, $P(a*_P P(b))=P(a)P^2(b)$. Thus $P$ is a Zinbiel algebra homomorphism from the second induced product to the first. Both differ in general from the transported product below.

\begin{prop}\mlabel{transport}
Let $(R,P)$ be a commutative Rota-Baxter algebra of weight zero, with induced Zinbiel product $x\circ_Py:=xP(y)$. The product  
\begin{equation}\mlabel{transportformula}
 P(x)\bullet P(y):=P(xP(y)),\quad x,y\in R,
\end{equation}
defines a Zinbiel algebra structure on $P(R)$. The homomorphism $P:(R,\circ_P)\to(P(R),\bullet)$ induces a Zinbiel algebra isomorphism from the quotient of $(R,\circ_P)$ by $\ker P$ to $(P(R),\bullet)$, and the symmetrization of $\bullet$ is the restriction of the original multiplication of $R$ to $P(R)$.
\end{prop}
\begin{proof}
If $P(x)=0$, then $P(xP(y))=P(x)P(y)-P(yP(x))=0$. If $P(y)=0$, then $xP(y)=0$. Hence $\ker P$ is a two-sided Zinbiel ideal of $(R,\circ_P)$, and the product in \meqref{transportformula} is well-defined and bilinear. The linear isomorphism $R/\ker P\to P(R)$ induced by $P$ transports the quotient Zinbiel structure to $\bullet$. Finally,
\[
 P(x)\bullet P(y)+P(y)\bullet P(x)=P(x*_P y)=P(x)P(y).
\]
This proves the last assertion, including closure under multiplication.
\end{proof}

When the Lie bracket is zero, the construction of Liu, Sheng and Bai \cite[Corollaries~4.20 and~4.21]{LiuShengBai20} induces a Zinbiel product
on $P(R)$ from the product $a\diamond b=P(a)b$ on $R$. The product in
\meqref{transportformula} is the opposite of the induced product.
Let $R=\bfk[t]$ and $P=I$, the integral with zero constant term. Then $P$ is injective and its image is $t\bfk[t]$. If $F=P(x)$ and $G=P(y)$, then $x=F'$ and \meqref{transportformula} becomes
\[
 F\bullet G=I(F'G).
\]
Differentiation is the inverse of this Zinbiel algebra isomorphism. Thus the sub-adjacent product on primitives is the original multiplication; while the sub-adjacent product on the integrands is the double product. In general, this transported product does not agree with the product induced directly by the restriction of $P$ to the Rota-Baxter subalgebra $P(R)$. For example, when $F=G=t$, we obtain $t^2/2$ for $\bullet$ and $tI(t)=t^3/2$ for the product induced by $P|_{P(R)}$.

We recall some background on the localization of weight-zero Rota-Baxter algebras. Let $(R,P)$ be a unital commutative Rota-Baxter algebra of weight zero. Suppose that its ordinary localization at a multiplicative subset $T$ has a linear decomposition $T^{-1}R=R\oplus K$ and identifies $R$ with its image. By \mcite[Theorem~3.4 and its proof]{CG14}, the Rota-Baxter localization $(\operatorname{Loc}_{\mathrm{RB}}(R,T),P_{\mathrm{loc}})$ has the underlying commutative algebra
\begin{equation}\mlabel{rbloctensor}
 T^{-1}R\otimes\operatorname{Sh}(K)=\bigoplus_{n\ge0}T^{-1}R\otimes K^{\otimes n},
\end{equation}
with the usual product on the first factor and the shuffle product on the second. The localization homomorphism is the inclusion of $R$ into $T^{-1}R\otimes\bfk$. The operator $P_{\mathrm{loc}}$ is defined by
\begin{equation}\mlabel{rblocshift}
 P_{\mathrm{loc}}(k_1\otimes\cdots\otimes k_n)=1\otimes k_1\otimes\cdots\otimes k_n,\quad k_i\in K,\quad n\ge1,
\end{equation}
on pure tensors. Here the input is regarded as an element of $T^{-1}R\otimes K^{\otimes(n-1)}$. The operator agrees with $P$ on $R$.
For comparison, let $(R_{\mathrm{loc}},P_{\mathrm{loc}})$ be the Rota-Baxter localization of $(\bfk[t],I)$ at the powers of $q:=1+t$. Since $\bfk[t,q^{-1}]=\bfk[t]\oplus q^{-1}\bfk[q^{-1}]$, by \mcite[Theorem~3.4]{CG14} the canonical homomorphism $\beta:\bfk[t,(1+t)^{-1}]\to R_{\mathrm{loc}}$ is a proper embedding. The inclusion of $\bfk[t]$ in the Rota-Baxter algebra $(\bfk[[t]],I)$ extends to a Rota-Baxter algebra homomorphism $\rho_0:R_{\mathrm{loc}}\to\bfk[[t]]$, since $1+t$ becomes invertible in the latter. Thus we identify a fraction with its image under $\beta$. Then $\rho_0(P_{\mathrm{loc}}((1+t)^{-1}))=I((1+t)^{-1})=\log(1+t)$, which is outside of the image of $\rho_0 \beta$ by Theorem~\mref{logstrict}. 

Under the unitalization of the differentiation isomorphism above, $1+x$ corresponds to $\mathbf1+1_R$, whereas the Rota-Baxter localization inverts $1_R+t$. The homomorphism $p_R$ of Eq.~\meqref{pR} sends $\mathbf1+1_R$ to $1_R+I(1_R)=1_R+t$. Thus the two localization procedures are related by this homomorphism, but they do not coincide in general. Their comparison through the universal enveloping Rota-Baxter algebra is given in Proposition~\mref{rbfactorization}.  

For a Zinbiel algebra $Z$, let $A:=\operatorname{Sym}(Z)$ be the symmetric algebra on its underlying vector space. By the free commutative Rota-Baxter algebra construction \mcite{Gub,GK}, the algebra
\[
 F_{\mathrm{RB}}(Z):=A\otimes\operatorname{Sh}(A),
 \quad P_F(a_0\otimes\cdots\otimes a_n):=1_A\otimes a_0\otimes\cdots\otimes a_n,
 \quad n\ge0,
\]
with the tensor product multiplication, is the free unital commutative weight-zero Rota-Baxter algebra on the vector space $Z$. Indeed, a linear homomorphism from $Z$ to a unital commutative Rota-Baxter algebra extends uniquely first to a unital algebra homomorphism from $A$ and then to a Rota-Baxter algebra homomorphism from $F_{\mathrm{RB}}(Z)$. Denote the canonical inclusion by $\jmath_Z:Z\to F_{\mathrm{RB}}(Z)$, $z\mapsto z\otimes1$.

Let $J_{\mathrm{RB}}$ be the Rota-Baxter ideal of $F_{\mathrm{RB}}(Z)$ generated by
\[
 \jmath_Z(a\circ_Z b)-\jmath_Z(a)P_F(\jmath_Z(b)),\quad a,b\in Z.
\]
Define $(E_Z,P_Z):=F_{\mathrm{RB}}(Z)/J_{\mathrm{RB}}$, with the induced Rota-Baxter operator $P_Z$, and let $\pi_Z:F_{\mathrm{RB}}(Z)\to E_Z$ be the quotient homomorphism. Then $\iota_Z:=\pi_Z\jmath_Z$ is a Zinbiel algebra homomorphism $Z\to\operatorname{Ind}(E_Z,P_Z)$ by the defining relations.

A {\bf universal enveloping unital commutative Rota-Baxter algebra} of $Z$ is a unital commutative weight-zero Rota-Baxter algebra $(E,P_E)$ with a Zinbiel algebra homomorphism $\iota:Z\to\operatorname{Ind}(E,P_E)$ with the property that, for every $(R,P)\in \mathbf{uCRB}_0$ and every Zinbiel algebra homomorphism  $f:Z\to\operatorname{Ind}(R,P)$, there is uniquely unital Rota-Baxter algebra homomorphism $\bar f:E\to R$ such that $f=\bar f\iota$. We denote the enveloping algebra by $U_{\mathrm{RB}}(Z)$.

\begin{prop}\mlabel{rbenvelope}
The Rota-Baxter algebra $(E_Z,P_Z)$ constructed above, together with $\iota_Z$, is a universal enveloping unital commutative Rota-Baxter algebra of $Z$. 
In particular, $(E_Z,P_Z)\cong U_{\mathrm{RB}}(Z)$,
and $U_{\mathrm{RB}}$ is left adjoint to
$\operatorname{Ind}$. 
\end{prop}

\begin{proof}
Let $(R,P)$ be a unital commutative Rota-Baxter algebra of weight zero and let $f:Z\to\operatorname{Ind}(R,P)$ be a Zinbiel algebra homomorphism. By the freeness, there is a unique Rota-Baxter algebra homomorphism $\widehat f:F_{\mathrm{RB}}(Z)\to R$ with $\widehat f\jmath_Z=f$. For $a,b\in Z$,
\[
 \widehat f\bigl(\jmath_Z(a\circ_Z b)-\jmath_Z(a)P_F(\jmath_Z(b))\bigr)
 =f(a\circ_Z b)-f(a)P(f(b))=0.
\]
Thus $J_{\mathrm{RB}}\subseteq\ker\widehat f$, and $\widehat f$ induces a Rota-Baxter algebra homomorphism $\bar f:E_Z\to R$ satisfying $\bar f\iota_Z=f$. If $g:E_Z\to R$ is a Rota-Baxter algebra homomorphism with $g\iota_Z=f$, then $g\pi_Z\jmath_Z=f$. Hence $g\pi_Z=\widehat f=\bar f\pi_Z$ by the freeness, and $g=\bar f$ by the surjectivity of $\pi_Z$. This proves the universal property.

For a Zinbiel algebra homomorphism $v:Z\to W$, it follows from the universal property that  
\begin{equation}\mlabel{rbenvelopemap}
 U_{\mathrm{RB}}(v):E_Z\to E_W,\quad
 U_{\mathrm{RB}}(v)\iota_Z=\iota_Wv.
\end{equation}
The uniqueness gives the identity and composition laws. The bijection $\bar f\mapsto\bar f\iota_Z$ between Rota-Baxter algebra homomorphisms $E_Z\to R$ and Zinbiel algebra homomorphisms $Z\to\operatorname{Ind}(R,P)$ is natural in both arguments by this equality and postcomposition. 
\end{proof}

This is the unital form of the enveloping construction; compare \mcite{Gub17}. We henceforth identify $(E_Z,P_Z)$ with $U_{\mathrm{RB}}(Z)$.

\subsection{Rota-Baxter comparison homomorphisms}\mlabel{rbcomparisongeneral}

Let $(R,P)$ be a nonzero unital commutative Rota-Baxter algebra of weight zero, and adjoin a separate scalar unit $\mathbf1$ to $(R,\circ_P)$. There is a unital commutative algebra homomorphism
\begin{equation}\mlabel{pR}
 p_R:\operatorname{Ind}^+(R,P)_*\longrightarrow R,
 \quad c\mathbf1+a\longmapsto c1_R+P(a).
\end{equation}
Its multiplicativity follows directly from the Rota-Baxter identity. 

For a Zinbiel algebra $Z$, the unitalization of the structure homomorphism $\iota_Z:Z\to\operatorname{Ind}(E_Z,P_Z)$ induces a unital algebra homomorphism $\widetilde Z_*\to\operatorname{Ind}^+(E_Z,P_Z)_*$. The composite of this homomorphism with $p_{E_Z}$ from
Eq.~\meqref{pR} is the unital algebra homomorphism
\begin{equation}\mlabel{sigmaZ}
 \sigma_Z:\widetilde Z_*\longrightarrow E_Z,\quad
 c1+z\longmapsto c1_{E_Z}+P_Z(\iota_Z(z)).
\end{equation}
For an augmented Zinbiel algebra homomorphism $f:\widetilde Z\to\widetilde W$, this construction implies that
\begin{equation}\mlabel{sigmanatural}
 U_{\mathrm{RB}}(f|_Z) \sigma_Z=\sigma_W f_*.
\end{equation}
Indeed, $U_{\mathrm{RB}}(f|_Z)$ preserves the Rota-Baxter operator and satisfies $U_{\mathrm{RB}}(f|_Z)\iota_Z=\iota_W(f|_Z)$.

For a localization pair $(\widetilde Z,S)$, use the notations $\widetilde L,L$ from Eq.~\meqref{locnotation} and put $A_S:=S^{-1}\widetilde Z_*$ for the ordinary localization. Then $S_P:=\sigma_Z(S)$ is a multiplicative subset of $E_Z$. The Rota-Baxter algebra homomorphism $E_Z\to(\bfk,0)$ induced by the zero Zinbiel algebra homomorphism sends $\sigma_Z(c1+z)$ to $c$, so $0\notin S_P$. Define the localized envelope and its operator by
\[
 (E_{Z,S},P_{Z,S}):=\operatorname{Loc}_{\mathrm{RB}}(E_Z,S_P),
 \quad (E_L,P_L):=U_{\mathrm{RB}}(L).
\]
We write
\begin{equation}\mlabel{rblocmap}
 j:E_Z\to E_{Z,S}
\end{equation}
for the Rota-Baxter localization homomorphism and $\iota_L:L\to\operatorname{Ind}(E_L,P_L)$ for the structure homomorphism of the envelope of $L$. The homomorphism $\sigma_L:\widetilde L_*\to E_L$ is given by Eq.~\meqref{sigmaZ} with $L$ in place of $Z$.

\begin{prop}\mlabel{rbfactorization}
For a Zinbiel localization pair $(\widetilde Z,S)$, there are unique homomorphisms
\begin{equation}\mlabel{rbcomparisonmaps}
 \gamma_{\widetilde Z,S}:E_{Z,S}\to E_L,\quad \delta:A_S\to E_{Z,S}
\end{equation}
of Rota-Baxter algebras and of unital commutative algebras, respectively, satisfying
\[
 \gamma_{\widetilde Z,S} j=U_{\mathrm{RB}}(i_S|_Z),\quad
 \delta \ell_S=j \sigma_Z.
\]
The comparison triangles in Diagrams~\meqref{introlocalization} and~\meqref{introrblocalization} are related by the commutative diagram of unital commutative algebras 

\begin{equation}\mlabel{comparisons}
\begin{tikzcd}[column sep=6em,row sep=3em]
 \widetilde Z_*\arrow[rr,"\maplink{localizationmaps}{(i_S)_*}"]\arrow[dr,"\maplink{localizationmaps}{\ell_S}"']\arrow[ddd,"\maplink{sigmaZ}{\sigma_Z}"'] & & (S^{-1}_{\circ}\widetilde Z)_*\arrow[ddd,"\maplink{sigmaZ}{\sigma_L}"]\\
 & S^{-1}\widetilde Z_*\arrow[ur,"\maplink{commcomparisonmap}{\alpha_{\widetilde Z,S}}"']\arrow[d,"\maplink{rbcomparisonmaps}{\delta}"] &\\
 & \operatorname{Loc}_{\mathrm{RB}}(U_{\mathrm{RB}}(Z),S_P)\arrow[dr,"\maplink{rbcomparisonmaps}{\gamma_{\widetilde Z,S}}"] &\\
 U_{\mathrm{RB}}(Z)\arrow[ur,"\maplink{rblocmap}{j}"]\arrow[rr,"\maplink{rbenvelopemap}{U_{\mathrm{RB}}(i_S|_Z)}"'] & & U_{\mathrm{RB}}(L).
\end{tikzcd}
\end{equation}
The three homomorphisms in the lower triangle are Rota-Baxter algebra homomorphisms. The two triangles commute by Proposition~\mref{compat} and the asserted factorization of $U_{\mathrm{RB}}(i_S|_Z)$, respectively.
\end{prop}
We call $\gamma_{\widetilde Z,S}$ the {\bf Rota-Baxter comparison homomorphism}.

\begin{proof}
By Eq.~\meqref{sigmanatural}, for $s\in S$ we have
\[
 U_{\mathrm{RB}}(i_S|_Z)(\sigma_Z(s))=\sigma_L(i_S(s)).
\]
Since $i_S(s)$ is a unit of $\widetilde L_*$, its image under $\sigma_L$ is a unit of $E_L$. Hence $U_{\mathrm{RB}}(i_S|_Z)$ inverts $S_P$. By the universal property of the Rota-Baxter localization, there
is a unique Rota-Baxter algebra homomorphism $\gamma_{\widetilde Z,S}$
such that $\gamma_{\widetilde Z,S}j=U_{\mathrm{RB}}(i_S|_Z)$.
Similarly, $j\sigma_Z$ inverts $S$ and hence factors uniquely as
$\delta\ell_S$, where $\delta$ is a unital algebra homomorphism. This proves the commutativity of the left trapezoid. For the right trapezoid, we have
$$ \gamma_{\widetilde Z,S} \delta \ell_S
 =\gamma_{\widetilde Z,S} j \sigma_Z
=U_{\mathrm{RB}}(i_S|_Z) \sigma_Z
=\sigma_L (i_S)_*
=\sigma_L \alpha_{\widetilde Z,S} \ell_S.
$$
By the universal property of the ordinary
localization, we have
$\gamma_{\widetilde Z,S}\delta=\sigma_L\alpha_{\widetilde Z,S}$,
as required.
\end{proof}

\begin{remark}\mlabel{rbnaturality}
Let $f:(\widetilde Z,S)\to(\widetilde W,T)$ be a homomorphism of localization pairs.
Write $L_Z:=\ker\varepsilon_{S^{-1}_\circ\widetilde Z}$ and $L_W:=\ker\varepsilon_{T^{-1}_\circ\widetilde W}$. Let $f_L:L_Z\to L_W$ be the restriction of $S^{-1}_\circ f$. Set $T_P:=\sigma_W(T)$. By Eq.~\meqref{sigmanatural}, the enveloping homomorphism $U_{\mathrm{RB}}(f|_Z):E_Z\to E_W$ sends $S_P$ into $T_P$. Thus it induces a homomorphism of Rota-Baxter localizations
\[
 h_f:E_{Z,S}\longrightarrow E_{W,T}.
\]
By the uniqueness in the Rota-Baxter localization, we have $h_{\operatorname{id}}=\operatorname{id}$ and $h_{gf}=h_g h_f$ for composable homomorphisms $f$ and $g$ of localization pairs. Thus $(\widetilde Z,S)\mapsto E_{Z,S}$ and $f\mapsto h_f$ define a functor to $\mathbf{uCRB}_0$.  By Section~\mref{functorial} and the enveloping adjunction, the assignments $(\widetilde Z,S)\mapsto U_{\mathrm{RB}}(L_Z)$ and $f\mapsto U_{\mathrm{RB}}(f_L)$ define another such functor. By the construction of $\gamma$ in Proposition~\mref{rbfactorization}, the two sides of
\begin{equation}\mlabel{gammanatural}
 U_{\mathrm{RB}}(f_L) \gamma_{\widetilde Z,S}=\gamma_{\widetilde W,T} h_f
\end{equation}
agree after composing with $j:E_Z\to E_{Z,S}$, since the resulting enveloping homomorphisms are induced by $f_L i_S|_Z=i_T|_W f|_Z$. Then the universal property of the Rota-Baxter localization leads to Eq.~\meqref{gammanatural}. Thus the Rota-Baxter comparison homomorphisms form a natural transformation between the two functors.
\end{remark}

\subsection{The kernel of the Rota-Baxter comparison homomorphism}\mlabel{rbkernel}

The homomorphism $p_R$ in Eq.~\meqref{pR} sends units of the unitalized double algebra to units of the original Rota-Baxter algebra. To determine the kernel of the Rota-Baxter comparison homomorphism, we first characterize the units of the unitalized double algebra.  

For a nonzero unital commutative Rota-Baxter algebra $(R,P)$ of weight zero, the image of $p_R$ is $B_P:=\bfk1_R+P(R)$. The subspaces $\bfk1_R$ and $P(R)$ have zero intersection: if $P(a)=c1_R$, it follows from the Rota-Baxter identity that $c^2 1_R=P(2ca)=2c^2 1_R$. Since $R$ is a nonzero unital algebra over a field, $c=0$. Thus $B_P=\bfk1_R\oplus P(R)$ as a vector space, and $p_R(c\mathbf1+a)=0$ implies $c=0$ and $P(a)=0$. Hence $\ker p_R$ identifies with $\ker P$ in the augmentation ideal. This kernel is square-zero, since $a*_P b=0$ for $a,b\in\ker P$.
But an element of a commutative unital algebra is a unit if and only if its class modulo a square-zero ideal is a unit: if $uv=1+w$ with $w^2=0$, then $u\bigl(v(1-w)\bigr)=1$. Thus $u\in\operatorname{Ind}^+(R,P)_*$ is a unit if and only if $p_R(u)$ is a unit of the subalgebra $B_P$ of $R$. 

\begin{prop}\mlabel{unit}
Let $(R,P)$ be a nonzero unital commutative Rota-Baxter algebra of weight zero. Let $c\in\bfk^\times$, $a\in R$ and $q:=c1_R+P(a)$. The following statements are equivalent:
\begin{enumerate}
\item\mlabel{unit:zin} $c\mathbf1+a$ is a unit in $\operatorname{Ind}^+(R,P)_*$;
\item\mlabel{unit:image} $q$ is a unit in $R$ and $q^{-1}\in \bfk1_R+P(R)$;
\item\mlabel{unit:formula} $q$ is a unit in $R$ and
\begin{equation}\mlabel{rb-unit-relation}
 P(aq^{-2})=c^{-1}1_R-q^{-1}.
\end{equation}
\end{enumerate}
If one of these equivalent conditions holds, then the inverse of $c\mathbf1+a$ is $c^{-1}\mathbf1-aq^{-2}$.
\end{prop}
\begin{proof}
Denote $B_P:=\bfk1_R+P(R)$. By the square-zero kernel description above, $c\mathbf1+a$ is a unit if and only if $q$ is a unit of $B_P$. Since $B_P$ is a unital subalgebra of $R$, the latter condition holds if and only if $q$ is a unit of $R$ with $q^{-1}\in B_P$. This proves the equivalence of (\mref{unit:zin}) and (\mref{unit:image}).

Suppose that (\mref{unit:zin}) holds. Since the augmentation is a unital algebra homomorphism, the inverse of $c\mathbf1+a$ has the form $c^{-1}\mathbf1+b$ for some $b\in R$. Applying $p_R$ to the inverse, we obtain $c^{-1}1_R+P(b)=q^{-1}$. By the multiplication of the unitalized double algebra, we have
\begin{align*}
 (c\mathbf1+a)*(c^{-1}\mathbf1+b)
 &=\mathbf1+cb+c^{-1}a+aP(b)+bP(a)\\
 &=\mathbf1+qb+a(c^{-1}1_R+P(b))\\
 &=\mathbf1+qb+aq^{-1}.
\end{align*}
Since this product equals $\mathbf1$, we have $qb+aq^{-1}=0$ in $R$. Thus $b=-aq^{-2}$. Substituting this into $c^{-1}1_R+P(b)=q^{-1}$, we get Eq.~\meqref{rb-unit-relation}. This proves (\mref{unit:formula}) and the last statement on the inverse.

Conversely, assume (\mref{unit:formula}) and set $b:=-aq^{-2}$. Then Eq.~\meqref{rb-unit-relation} implies that $c^{-1}1_R+P(b)=q^{-1}$. It is similar to prove that $(c\mathbf1+a)*(c^{-1}\mathbf1+b)=\mathbf1$. Since $qb+aq^{-1}=0$, we know that (\mref{unit:zin}) holds.
\end{proof}

For a Zinbiel localization pair $(\widetilde Z,S)$, adapt the notation of Proposition~\mref{rbfactorization}. For $s=c_s1+z_s\in S$, put
\[
 a_s:=j(\iota_Z(z_s)),\quad q_s:=j(\sigma_Z(s))=c_s1_{E_{Z,S}}+P_{Z,S}(a_s).
\]
Since $j$ inverts $S_P=\sigma_Z(S)$, each $q_s$ is a unit of $E_{Z,S}$. 

\begin{theorem}\mlabel{comparison}
For a Zinbiel localization pair $(\widetilde Z,S)$, let $J$ be the Rota-Baxter ideal of $E_{Z,S}$ generated by
\begin{equation}\mlabel{gens}
 P_{Z,S}(a_s q_s^{-2})+q_s^{-1}-c_s^{-1}1_{E_{Z,S}},\quad s\in S.
\end{equation}
Then the Rota-Baxter comparison homomorphism $\gamma_{\widetilde Z,S}:E_{Z,S}\to E_L$ of Proposition~\mref{rbfactorization} is surjective with kernel $J$. 
\end{theorem}

\begin{proof}
By Proposition~\mref{rbfactorization}, the Rota-Baxter comparison homomorphism $\gamma:=\gamma_{\widetilde Z,S}$ is well defined. The homomorphism $E_Z\to(\bfk,0)$ described in Section~\mref{rbcomparisongeneral} extends to $E_{Z,S}$. For each $s\in S$, the unital extension of $\iota_L$ sends $i_S(s)$ to a unit in the unitalized double algebra of $E_L$. Its value is $c_s\mathbf1+\gamma(a_s)$, and $\gamma(q_s)=c_s1_{E_L}+P_L(\gamma(a_s))$. Proposition~\mref{unit} implies that $\gamma$ kills each element in Eq.~\meqref{gens}, so it induces $\bar\gamma:E_{Z,S}/J\to E_L$.

Let $\pi:E_{Z,S}\to E_{Z,S}/J$ be the quotient homomorphism and let $\overline P$ be the induced Rota-Baxter operator. The ideal $J$ is proper, since the homomorphism from $E_{Z,S}$ to $(\bfk,0)$ described above annihilates its generators. Each $\pi(q_s)$ is a unit and
\[
 \overline P\bigl(\pi(a_s)\pi(q_s)^{-2}\bigr)
 =c_s^{-1}1_{E_{Z,S}/J}-\pi(q_s)^{-1}.
\]
By Proposition~\mref{unit}, the unital extension $g:\widetilde Z\to\operatorname{Ind}^+(E_{Z,S}/J,\overline P)$ of the Zinbiel algebra homomorphism $\pi j\iota_Z$ sends every $s\in S$ to a unit of the sub-adjacent algebra. Therefore, there is a unique augmented Zinbiel algebra homomorphism $\bar g:\widetilde L\to\operatorname{Ind}^+(E_{Z,S}/J,\overline P)$ extending $g$. By the universal property of $E_L$, the restriction $\bar g|_L$
induces a unique Rota-Baxter algebra homomorphism
$\psi:E_L\to E_{Z,S}/J$ satisfying $\psi\iota_L=\bar g|_L$.

The two homomorphisms $\psi \bar\gamma \pi$ and $\pi$ from $E_{Z,S}$ to $E_{Z,S}/J$ agree after composing with $j \iota_Z$, by the construction of $\bar g$. Then they further agree after composition with $j$ by the universal property of the enveloping Rota-Baxter algebra $E_Z$ and then on $E_{Z,S}$ by the Rota-Baxter localization universal property. Surjectivity of $\pi$ implies that $\psi \bar\gamma=\operatorname{id}_{E_{Z,S}/J}$. Conversely, the augmented Zinbiel algebra homomorphisms $\widetilde L\to\operatorname{Ind}^+(E_L,P_L)$ induced by $\bar\gamma \psi \iota_L$ and $\iota_L$ agree after composing with $i_S$. By the uniqueness of the Zinbiel localization they are equal. It follows from the universal property of the enveloping Rota-Baxter algebra $E_L$ that $\bar\gamma \psi=\operatorname{id}_{E_L}$. Thus $\bar\gamma$ is an isomorphism, which proves the assertions about $\gamma$.
\end{proof}

Suppose $S$ is generated by $T\subseteq S$ as a
multiplicative submonoid of $\widetilde Z_*$.
Let $J_T$ be the Rota-Baxter ideal of $E_{Z,S}$
generated by
\[
 P_{Z,S}(a_s q_s^{-2})+q_s^{-1}
 -c_s^{-1}1_{E_{Z,S}},\quad s\in T.
\]
By Proposition~\mref{unit}, the induced augmented
Zinbiel algebra homomorphism
\[
 g_T:\widetilde Z\longrightarrow
 \operatorname{Ind}^+(E_{Z,S}/J_T,\overline P)
\]
sends every $s\in T$, and hence every $s\in S$,
to a unit of the sub-adjacent algebra.
Applying Proposition~\mref{unit} again, we have
$J\subseteq J_T$. Since $J_T\subseteq J$ by
definition, we obtain $J_T=J$.

In particular, if $S$ is generated by a single
element $s$, then $\ker\gamma_{\widetilde Z,S}$
is generated as a Rota-Baxter ideal by the
single element
\[
 P_{Z,S}(a_s q_s^{-2})+q_s^{-1}
 -c_s^{-1}1_{E_{Z,S}}.
\]

\begin{coro}\mlabel{rb-free-comparison}
Let $V$ be a vector space and $Z:=F_{\mathrm{Zin}}(V)$, with unitalization $\widetilde Z$. For a nonzero $v\in V$, take $S$ to be the multiplicative set generated by $1+v$. Then the commutative comparison homomorphism $\alpha_{\widetilde Z,S}$ is injective but not surjective, whereas the Rota-Baxter comparison homomorphism $\gamma_{\widetilde Z,S}$ is surjective but not injective.
\end{coro}
\begin{proof}

The assertion about the commutative comparison homomorphism follows from Corollary~\mref{freeV}. The surjectivity of the Rota-Baxter comparison homomorphism follows from Theorem~\mref{comparison}. Choose a linear functional $\lambda:V\to\bfk$ with $\lambda(v)=1$. By the freeness, the linear homomorphism $V\to R$, $w\mapsto\lambda(w)1_R$, where $(R,P):=(\bfk[t],I)$, extends uniquely to a Zinbiel algebra homomorphism $Z\to\operatorname{Ind}(R,P)$. By the enveloping adjunction, there is a unital Rota-Baxter algebra homomorphism $E_Z\to R$ carrying $\iota_Z(v)$ to $1_R$ and $\sigma_Z(1+v)$ to $q:=1+t$. The composite $E_Z\to R\to R_{\mathrm{loc}}$, with the Rota-Baxter localization of Section~\mref{rbcomparison}, inverts $S_P$ and induces a Rota-Baxter algebra homomorphism $h:E_{Z,S}\to R_{\mathrm{loc}}$. For $s=1+v$, we have $h(a_s)=1_R$, $h(q_s)=q$ and $c_s=1$. Hence
\[
 h\bigl(P_{Z,S}(a_s q_s^{-2})+q_s^{-1}-1_{E_{Z,S}}\bigr)=P_{\mathrm{loc}}(q^{-2})-t/q.
\]
Write $A:=\bfk[q,q^{-1}]$ and $W:=\operatorname{span}_{\bfk}\{q^{-m}:m\ge1\}$. The decomposition $A=R\oplus W$ and Eqs.~\meqref{rbloctensor}--\meqref{rblocshift} identify $R_{\mathrm{loc}}$ with $A\otimes\operatorname{Sh}(W)$ and the displayed image with
\[
 1\otimes q^{-2}-(t/q)\otimes1.
\]
The first term is nonzero in $A\otimes W$ and the second lies in $A\otimes\bfk$. They belong to distinct direct summands, so their difference is nonzero. The generator in $E_{Z,S}$ is therefore nonzero. By Theorem~\mref{comparison} it belongs to the kernel of $\gamma_{\widetilde Z,S}$. This proves the noninjectivity.
\end{proof}

Thus even for free Zinbiel algebras the two comparison homomorphisms need not be isomorphisms. The relations in Eq.~\meqref{gens} are precisely the additional conditions needed to enforce the inversion for the unitalized double product in the Rota-Baxter localization of the envelope.

\medskip
\noindent
\textbf{Acknowledgments.} This work was supported by the National Natural Science Foundation of China (12671029) and Scientific Research Foundation for High-level Talents of Anhui University of Science and Technology (2024yjrc49).

\noindent
\textbf{Declaration of interests.} The authors declare no conflict of interest.

\smallskip

\noindent
{\bf Data availability. } Data sharing is not applicable as no new data were created or analyzed.

\end{document}